\documentclass[review,onealgnum]{siamart251216}

\usepackage[a4paper,margin=29mm,headheight=14pt]{geometry}
\usepackage[T1]{fontenc}
\usepackage{lmodern,microtype,amsmath,amssymb,mathtools,bm,mathrsfs}
\usepackage{booktabs,array,enumitem,algorithm,graphicx,tikz}
\usetikzlibrary{arrows.meta,positioning,calc}
\usepackage[numbers,sort&compress]{natbib}

\hypersetup{hidelinks,bookmarksnumbered}
\usepackage[table]{xcolor}
\setlist{leftmargin=*,itemsep=3pt,topsep=4pt}
\allowdisplaybreaks[2]
\newtheorem{assumption}{Assumption}[section]
\newtheorem{remark}{Remark}[section]
\numberwithin{equation}{section}
\crefname{algorithm}{Algorithm}{Algorithms}
\crefname{assumption}{Assumption}{Assumptions}
\Crefname{assumption}{Assumption}{Assumptions}
\newcommand{\R}{\mathbb R}
\newcommand{\eps}{\varepsilon}
\newcommand{\norm}[1]{\lVert#1\rVert}
\newcommand{\ip}[2]{\langle#1,#2\rangle}
\newcommand{\ball}{\overline{\mathbb B}}
\newcommand{\Ot}{\widetilde O}

\newcommand{\Qc}[2]{Q_{#1}^{\mathrm{#2}}}
\newcommand{\hh}{\widehat}
\newcommand{\ind}{\mathbf 1}
\newcommand{\Lip}{\operatorname{Lip}}
\newcommand{\diag}{\operatorname{diag}}
\newcommand{\diam}{\operatorname{diam}}

\DeclareMathOperator*{\argmin}{arg\,min}

\headers{Second-Order Complexity for Minimax Optimization}{Y. Guo and Z. Xu}

\title{An Order-Optimal Second-Order Algorithm for Nonconvex--Concave Minimax Optimization}
\author{Yan Guo\thanks{Qian Weichang College, Shanghai University, Shanghai, China (\email{guoy@shu.edu.cn}).} \and Zi Xu\thanks{Department of Mathematics, Shanghai University, Shanghai, China (\email{xuzi@shu.edu.cn}).}}
\begin{document}
\nolinenumbers
\maketitle
\begin{abstract}
In this paper, we propose an accelerated proximal cubic regularization
(APCR) algorithm for nonconvex--concave minimax problems. The dual
feasible set is compact and convex, and the joint gradient and Hessian
are Lipschitz continuous. Without assuming strong concavity in the
dual variable, we prove that APCR finds a point at which the gradient
norm of the Moreau envelope is at most $\eps$ in $O(\eps^{-18/7})$
full-Hessian oracle calls for fixed positive problem parameters.
We further establish a matching
$\Omega(\eps^{-18/7})$ lower bound for randomized algorithms with
adaptive queries and arbitrary outputs. To the best of our knowledge,
APCR is the first second-order algorithm attaining the optimal oracle
complexity in $\eps$ for this problem class and stationarity criterion.
The key to the upper bound is a dual objective gap estimate for primal
recovery, together with a bound on the cost of successive primal
minimizations. We also show that the optimal complexity for
Hessian--vector products remains $\Theta(\eps^{-3})$, the same as
for first-order queries.
\end{abstract}



\section{Introduction}\label{sec:intro}
We consider the following minimax optimization problem
\begin{equation}\label{eq:problem}
 \min_{x\in\R^{d_x}}\Phi(x),\qquad \Phi(x):=\max_{y\in Y} f(x,y),
\end{equation}
where $Y\subset\R^{d_y}$ is a nonempty compact convex set and
$f\colon\R^{d_x}\times Y\to\R$ is twice continuously differentiable.
For any given $x$, $f(x,\cdot)$ is concave on $Y$, and for any given
$y$, $f(\cdot,y)$ may be nonconvex. Problem \eqref{eq:problem} arises
in robust optimization \citep{bental}, adversarial training
\citep{madry}, group distributionally robust learning \citep{sagawa},
and agnostic federated learning \citep{mohri}. In the last two
applications, the objective is linear in the distribution $y$ over
groups or clients. Several distributions may attain the same
worst-case loss.

Most existing second-order algorithms for nonconvex minimax
optimization assume that $f(x,\cdot)$ is strongly concave.
For instance, when $Y=\R^{d_y}$, differentiating the optimality
condition at the unique maximizer $y^*(x)$ gives
\[
 \nabla^2\Phi(x)=f_{xx}-f_{xy}f_{yy}^{-1}f_{yx},
\]
where the derivatives are evaluated at $(x,y^*(x))$. This formula
allows one to approximate $\nabla^2\Phi(x)$ by computing an approximate
maximizer \citep{mcn}. For \eqref{eq:problem}, $f_{yy}$ can be
singular and $\Phi$ can be nonsmooth. For example, if $f(x,y)=xy$
and $Y=[-1,1]$, then $\Phi(x)=|x|$. Even for $f(x,y)=xy-y^2/2$
on the same set, $\Phi'(x)=\Pi_Y(x)$ is nondifferentiable at $x=\pm1$.

We measure stationarity by $\norm{\nabla E_L(x)}\le\eps$, where
$E_L$ is the Moreau envelope of $\Phi$ defined in \eqref{eq:env}.
For this criterion, the optimal first-order oracle complexity is
$\Theta(\eps^{-3})$ \citep{pan,mcegm,wu}. Can second-order
information improve this bound without strong concavity?
In this paper, we show that the optimal full-Hessian oracle complexity
is $\Theta(\eps^{-18/7})$ when the Hessian is Lipschitz continuous
with a prescribed constant. We also show that the improvement
requires access to the full Hessian if each Hessian--vector product
(HVP) is charged separately.

\subsection{Related work}
\paragraph{Nonconvex--strongly concave minimax problems}
For finding an approximate first-order stationary point of $\Phi$,
two-time-scale gradient descent ascent \citep{lin} and accelerated
proximal methods \citep{linnear,zhangyang} have been extensively
studied. Second-order methods include cubic regularization
\citep{mcn,cubiclocal}, trust-region methods \citep{tr}, gradient
norm regularization \citep{gr}, and homogeneous second-order
methods \citep{hsda}. Recently, \citet{ecrn} applied cubic
regularization to the Moreau envelope. \citet{zhang} studied
full-Hessian complexity under strong concavity, using primal
elimination in proximal subproblems and a sequence of chains for
the lower bound. Our analysis allows nonunique dual maximizers
and a nonsmooth value function.

\paragraph{Nonconvex--concave minimax problems}
For projected primal--dual stationarity, the alternating gradient
projection algorithm \citep{agp} and its zeroth-order variant
\citep{df} have been proposed. For Moreau envelope stationarity,
Prox-DIAG \citep{thekumparampil} and Minimax-PPA \citep{linnear}
require $\Ot(\eps^{-3})$ gradient evaluations. Tracked-FOAM
\citep{pan} and MC-EGM \citep{mcegm} remove the logarithmic factors.
Matching lower bounds hold for deterministic \citep{pan} and
randomized \citep{wu} algorithms. Related second-order results
concern finite maxima of smooth functions \citep{cartiscomposite}
and local convergence to strict local minimax points
\citep{newtonminimax}. \Cref{tab:intro} lists representative
bounds and their stationarity criteria.

\begin{table}[htbp]
\centering
\caption{Oracle upper bounds for fixed problem parameters.
NC--SC and NC--C denote nonconvex--strongly concave and
nonconvex--concave problems, respectively. SOSP denotes approximate
second-order stationarity of $\Phi$ and ME denotes
$\norm{\nabla E_L(x)}\le\eps$.}\label{tab:intro}
\small
\begin{tabular*}{\linewidth}{@{\extracolsep{\fill}}llcll@{}}
\toprule
Algorithm & Class & Criterion & Oracle & Upper bound\\
\midrule
MCN \citep{mcn} & NC--SC & SOSP & Full Hessian & $\Ot(\eps^{-3/2})$\\
GRTR \citep{gr} & NC--SC & SOSP & Full Hessian & $\Ot(\eps^{-3/2})$\\
Prox-DIAG \citep{thekumparampil} & NC--C & ME & First order & $\Ot(\eps^{-3})$\\
Tracked-FOAM \citep{pan} & NC--C & ME & First order & $O(\eps^{-3})$\\
APCR (\cref{th:basic}) & NC--C & ME & Full Hessian & $O(\eps^{-18/7})$\\
\bottomrule
\end{tabular*}
\end{table}

\paragraph{Convex--concave minimax problems}
For the primal--dual gap criterion, zeroth- and first-order
algorithms have been studied in \citep{sadiev,mirrorprox,ouyangxu}.
Second- and higher-order algorithms exploit smoothness of the
saddle function \citep{msvi,lf,perseus,aipe,chenhigher,zhanghigher,lihigher}.
For strongly convex--concave problems with bounded $Y$, regularizing
only the dual variable with a quadratic of curvature
$\Theta(\eps/D^2)$ and applying \citet[Theorem~5.4]{aipe} gives
an $\Ot(\eps^{-2/7})$ bound under the assumptions of that theorem.
The proximal subproblems of \eqref{eq:problem} have this one-sided
strong convexity.
Lower bounds for convex \citep{garg} and nonconvex \citep{cdhs}
minimization alone do not account for the cost of these subproblems.

\subsection{Contributions}
Let $L$ and $\rho$ bound the Lipschitz constants of $\nabla f$ and
$\nabla^2 f$, respectively, and let $D$ and $\Delta$ bound the
diameter of $Y$ and the initial optimality gap. We fix these four
positive parameters in the following discussion.

First, we propose an accelerated proximal cubic regularization
(APCR) algorithm. Minimizing $f(u,y)+L\norm{u-x}^2$ in $u$ yields,
after a change of sign, a smooth convex function of $y$.
We prove that a dual objective gap of order $\eps^2/L$ suffices
for primal recovery, regardless of the distance to a dual solution.
We further bound the distance between successive evaluation points
of the accelerated cubic method. As a result, four Newton steps suffice for each primal solve
after a short initial sequence of iterations. Including the cost
of this initial sequence, APCR uses $O(\eps^{-4/7})$ full-Hessian
queries per outer iteration and $O(\eps^{-18/7})$ in total
(\cref{th:basic}).

Second, we establish a lower bound of $\Omega(\eps^{-18/7})$
even for randomized algorithms (\cref{th:lower}). We couple
$\Theta(\eps^{-2})$ stages, each requiring $\Theta(\eps^{-4/7})$
queries, while keeping the dual diameter and the Lipschitz constants
bounded. The lower bound also holds for a subclass with an everywhere
singular dual Hessian and a nonsmooth value function. To the best of
our knowledge, APCR is the first second-order algorithm with a
matching lower bound in $\eps$ for \eqref{eq:problem} under
\cref{def:stationary}.

Finally, we propose an inexact APCR (IAPCR) algorithm that uses
$O(\eps^{-3})$ HVPs and $\Ot(\eps^{-18/7})$ additional first-order
queries (\cref{th:iapcr}). We characterize the optimal complexity
of all three oracles in \cref{th:separation}. \Cref{tab:hessian-bound}
summarizes the results.

\begin{table}[htbp]
\centering
\caption{Optimal deterministic and randomized oracle complexities
for \eqref{eq:problem} under \cref{def:stationary}, with fixed
$L,D,\Delta>0$.}\label{tab:hessian-bound}
\small
\begin{tabular*}{\linewidth}{@{\extracolsep{\fill}}lccc@{}}
\toprule
Bound on $\Lip(\nabla^2 f)$ & First order & HVP & Full Hessian\\
\midrule
No prescribed bound & $\Theta(\eps^{-3})$ & $\Theta(\eps^{-3})$ & $\Theta(\eps^{-3})$\\
Fixed $\rho>0$ & $\Theta(\eps^{-3})$ & $\Theta(\eps^{-3})$ & $\Theta(\eps^{-18/7})$\\
\bottomrule
\end{tabular*}
\end{table}

\paragraph{Notation}
We use the Euclidean inner product $\ip{\cdot}{\cdot}$, its norm
$\norm{\cdot}$, and the induced operator norm. We denote a closed
ball by $\ball(c,r)$, projection onto a closed convex set $C$ by
$\Pi_C$, and its normal cone at $z\in C$ by
$N_C(z)=\{v:\ip{v}{w-z}\le0\ \forall w\in C\}$. We use orthonormal
coordinates on the affine hull of $Y$ and restrict dual derivatives
accordingly. The symbols $\lesssim$ and $\asymp$ denote one- and
two-sided bounds up to constant factors, respectively. When only
$\eps$ varies, these factors may depend on the fixed problem
parameters. The notation $\Ot$ suppresses logarithmic factors.

We present APCR and its inexact version in \cref{sec:basic}, prove
the lower bounds in \cref{sec:lower}, and report numerical results in
\cref{sec:experiments}. \Cref{sec:conclusion} concludes.

\section{Accelerated proximal cubic regularization}\label{sec:basic}

\subsection{Preliminaries}\label{sec:pre}
We make the following assumptions on \eqref{eq:problem}.

\begin{assumption}[Problem structure]\label{ass:dual}
The set $Y$ is known, nonempty, compact and convex, with $\diam Y\le D$.
For each $x$, $f(x,\cdot)$ is concave on $Y$.
\end{assumption}

\begin{assumption}[Lipschitz continuity of the gradient]\label{ass:smooth}
The function $f$ is twice continuously differentiable
on a neighborhood of $\R^{d_x}\times Y$.
For some $L>0$,
\[
\norm{\nabla f(z)-\nabla f(z')}
\le L\norm{z-z'},
\qquad
\forall z,z'\in\R^{d_x}\times Y.
\]
\end{assumption}

\begin{assumption}[Lipschitz continuity of the Hessian]\label{ass:hess}
For some $\rho>0$,
\[
\norm{\nabla^2 f(z)-\nabla^2 f(z')}
\le \rho\norm{z-z'},
\qquad
\forall z,z'\in\R^{d_x}\times Y.
\]
\end{assumption}

\begin{assumption}[Initial optimality gap]\label{ass:gap}
A given initial point $x_0$ satisfies $\Phi(x_0)-\inf\Phi\le\Delta$.
\end{assumption}
Let $\mathcal F(L,\rho,D,\Delta)$ denote this class, where
$L,\rho,D>0$ and $\Delta\ge0$. Without \cref{ass:hess}, we retain
the twice continuous differentiability in \cref{ass:smooth}.

\paragraph{Stationarity criterion}
Following \citet{davis} and \citet{lin}, we define the Moreau envelope of $\Phi$ by
\begin{equation}\label{eq:env}
 E_L(x):=\min_{u\in\R^{d_x}}\{\Phi(u)+L\norm{u-x}^2\},
\end{equation}
where $L$ is as in \cref{ass:smooth}. Write $p(x)$ for the minimizer
in \eqref{eq:env}.

\begin{lemma}[Properties of the Moreau envelope]\label[lemma]{lem:env}
Suppose that \cref{ass:dual,ass:smooth} hold. Then $\Phi$ is
$L$-weakly convex, the minimizer $p(x)$ in \eqref{eq:env} is unique,
and
\[
 \nabla E_L(x)=2L(x-p(x)),\qquad \inf E_L=\inf\Phi,\qquad E_L(x)\le\Phi(x).
\]
\end{lemma}
\begin{proof}
For each $y$, $f(\cdot,y)+(L/2)\norm{\cdot}^2$ is convex, hence
so is $\Phi+(L/2)\norm{\cdot}^2$. The objective in \eqref{eq:env} is
therefore $L$-strongly convex and coercive. Adding its strong convexity
inequalities for the two centers $x,x'$ gives
\[
 L\norm{p(x)-p(x')}^2
 \le 2L\ip{x-x'}{p(x)-p(x')}.
\]
Thus $p$ is $2$-Lipschitz. Evaluating each minimum at the other
minimizer gives, for $d=x'-x$,
\[
 2L\ip{x-p(x')}{d}+L\norm d^2\le E_L(x')-E_L(x)
 \le 2L\ip{x-p(x)}d+L\norm d^2 .
\]
This proves the gradient formula. Taking $u=x$ gives
$\inf\Phi\le E_L(x)\le\Phi(x)$ and hence $\inf E_L=\inf\Phi$.
\end{proof}

\begin{definition}\label{def:stationary}
For any given $\eps>0$, a point $\bar x\in\R^{d_x}$ is called an
$\eps$-stationary point of \eqref{eq:problem} if
$\norm{\nabla E_L(\bar x)}\le\eps$.
\end{definition}

By \cref{lem:env} and the optimality of $p(\bar x)$, any
$\eps$-stationary point $\bar x$ satisfies
\begin{equation}\label{eq:transfer}
 \norm{\bar x-p(\bar x)}\le\frac{\eps}{2L},\qquad
 \nabla\Phi(p(\bar x))=\nabla E_L(\bar x)
 \quad\text{if $\Phi$ is differentiable at $p(\bar x)$}.
\end{equation}
In particular, we test stationarity at the returned point $\bar x$.

\paragraph{Oracle model}
We consider three exact oracles with joint derivatives in $(x,y)$,
\[
\begin{aligned}
 \mathcal O_1(x,y)&=(f(x,y),\nabla f(x,y)),\\
 \mathcal O_{\rm hv}(x,y;v)&=(f(x,y),\nabla f(x,y),\nabla^2 f(x,y)v),\\
 \mathcal O_2(x,y)&=(f(x,y),\nabla f(x,y),\nabla^2 f(x,y)).
\end{aligned}
\]
Queries must satisfy $(x,y)\in\R^{d_x}\times Y$. An HVP query
specifies $(x,y,v)$ before the reply and costs one call per direction.
The algorithm knows $x_0\in\R^{d_x}$, $Y$, $y_0\in Y$,
$L,D,\Delta,\eps$, and $\rho$ when prescribed. We count all calls,
including those used for the primal minimizations. Computations with
$Y$ and previous replies, such as solving a known cubic model, are free.

For $i\in\{1,\mathrm{hv},2\}$, let $\Qc{i}{det}$ and $\Qc{i}{ran}$
be the minimum worst-case query budgets for finding an
$\eps$-stationary point with oracle $\mathcal O_i$ over all finite
dimensions. A deterministic algorithm must succeed on every instance,
and a randomized one with probability at least $2/3$ on each instance.
Queries may be adaptive and the output arbitrary. We write $Q_i$
for bounds valid in both settings.

\subsection{The APCR algorithm}\label{sec:apcr}
By \cref{lem:env}, evaluating $\nabla E_L(x)$ amounts to finding
the proximal point $p(x)$, which solves the minimax problem
\begin{equation}\label{eq:proximal-minimax}
 \min_{u\in\R^{d_x}}\max_{y\in Y}G_x(u,y),\qquad
 G_x(u,y):=f(u,y)+L\norm{u-x}^2,
\end{equation}
where $G_x(\cdot,y)$ is $L$-strongly convex. Minimizing first in
$u$ leads to the dual problem
\begin{equation}\label{eq:reduce}
 \min_{y\in Y} h_x(y),\qquad h_x(y):=-G_x(s_x(y),y),\qquad
 s_x(y):=\argmin_u G_x(u,y).
\end{equation}
By \cref{lem:reduction,lem:recover}, $h_x$ is smooth and convex,
and every minimizer $y_*$ gives the same primal solution
$s_x(y_*)=p(x)$ of \eqref{eq:proximal-minimax}. APCR first minimizes
$h_{x_k}$ approximately by accelerated cubic regularization and then
recovers an approximate proximal point by gradient descent. Within
each dual solve we reuse the preceding primal iterate to evaluate
the next reduced derivative. This allows us to attain the optimal
query bound without a logarithmic factor.

In \cref{alg:basic}, $g_t^k,H_t^k$ approximate the gradient and
Hessian of $h_{x_k}$ at the extrapolation point $c_t^k$. The accuracy
parameters are given in \eqref{eq:outer-accuracy},
\eqref{eq:model-precision}, and \eqref{eq:precision}, and the
iteration limit $T$ in \eqref{eq:budget}.

\begin{algorithm}[H]
\caption{Accelerated Proximal Cubic Regularization (APCR)}\label{alg:basic}
% \small
\begin{enumerate}[label=\textbf{Step \arabic*.},align=left,leftmargin=4em,labelsep=.5em,itemsep=2pt,topsep=3pt]

\item Given $x_0\in\R^{d_x}$, $y_0\in Y$, and $\eps>0$, set
$\gamma=4\sqrt2\rho$ and $k=0$.
\item Apply accelerated cubic regularization to minimize $h_{x_k}$ over $Y$.
\begin{enumerate}[label=(\alph*),leftmargin=1.7em,itemsep=2pt,topsep=2pt]
\item Set $t=1$, $w_0^k=v_0^k=y_0$, $A_0=0$, and $\ell_1=\gamma D$.
\item Compute $a'_t,A'_t,c_t^k$ by \eqref{eq:extrapolate} and
$g_t^k,H_t^k$ by \eqref{eq:schur}. At the first evaluation use
\eqref{eq:primal-gd}. Thereafter take four Newton steps
\eqref{eq:newton} from the preceding primal iterate, reverting to
\eqref{eq:primal-gd} if the residual exceeds $L\tau$. Solve
\begin{equation}\label{eq:cubic}
 z_t^k=\argmin_{y\in Y}\left\{
 \ip{g_t^k}{y-c_t^k}+\tfrac12\ip{y-c_t^k}{H_t^k(y-c_t^k)}
 +\tfrac{\gamma}{3}\norm{y-c_t^k}^3\right\}.
\end{equation}
\item Compute $\lambda_t$ and $n_t$ by \eqref{eq:cubic-opt}.
If $\lambda_t\le\lambda_0$, set $\hh y_k=z_t^k$ and go to Step~3.
Otherwise, evaluate $g(z_t^k)$ with the same solver and update
by \eqref{eq:accelerate}.
If $t=T$, set $\hh y_k=w_T^k$ and go to Step~3.
Otherwise, set $t=t+1$ and go to Step~2(b).
\end{enumerate}
\item Compute $\hh p_k$ by \eqref{eq:primal-gd} at $\hh y_k$
with tolerance $\tau_{\rm out}$.
\item If $2L\norm{x_k-\hh p_k}\le3\eps/4$, stop and return $x_k$.
Otherwise, set $x_{k+1}=\hh p_k$, $k=k+1$, and go to Step~2.
\end{enumerate}
\end{algorithm}

\subsection{Complexity analysis of the APCR algorithm}\label{sec:complexity}
Fix $x=x_k$, abbreviate $G_x,s_x,h_x$ by $G,s,h$, and omit $k$ on
the inner iterates. We first relate the accuracy in Step~2 to the
error in Step~3.

\begin{lemma}[Regularity of the reduced objective]\label[lemma]{lem:reduction}
Under \cref{ass:dual,ass:smooth}, $s$ is $1$-Lipschitz and $h$ is convex,
with
\begin{equation}\label{eq:schur}
 \nabla h(y)=-f_y,\qquad
 \nabla^2 h(y)=-f_{yy}+f_{yu}(f_{uu}+2LI)^{-1}f_{uy},
\end{equation}
where all derivatives of $f$ are evaluated at $(s(y),y)$.
Moreover, $0\preceq\nabla^2h(y)\preceq2LI$.
If \cref{ass:hess} also holds, then
$\Lip(\nabla^2h)\le4\sqrt{2}\rho$.
\end{lemma}

\begin{proof}
Write $H=f_{uu}+2LI$ and $B=f_{uy}$. By \cref{ass:smooth},
$LI\preceq H\preceq3LI$ and $\norm B\le L$. Differentiating
$G_u(s(y),y)=0$ gives $Ds=-H^{-1}B$ and $\norm{Ds}\le1$.
At a boundary point the implicit function theorem gives a local
extension since $f$ is defined on a neighborhood and $H$ is
nonsingular. The chain rule gives \eqref{eq:schur}. By concavity
and smoothness, both $-f_{yy}$ and $B^\top H^{-1}B$ lie between
$0$ and $LI$.

For $K=-f_{yy}+B^\top H^{-1}B$ at two joint points $z_1,z_2$,
use $H_1^{-1}-H_2^{-1}=H_1^{-1}(H_2-H_1)H_2^{-1}$ to obtain
\begin{align}
 \norm{K_1-K_2}
 &\le \norm{(f_{yy})_1-(f_{yy})_2}+2\norm{B_1-B_2}
      +L^2\norm{H_1^{-1}-H_2^{-1}}\nonumber\\
 &\le 4\rho\norm{z_1-z_2}.\label{eq:block}
\end{align}
Letting $z_i=(s(y_i),y_i)$, $i=1,2$, we have
$\norm{z_1-z_2}\le\sqrt{2}\norm{y_1-y_2}$. Substituting this
inequality into \eqref{eq:block} completes the proof.
\end{proof}

\begin{lemma}[Dual objective gap and proximal point accuracy]\label[lemma]{lem:recover}
Under \cref{ass:dual,ass:smooth}, for $h_*=\min_Y h$ and every $y\in Y$,
\begin{equation}\label{eq:recover}
 h_*=-E_L(x),\qquad
 \frac L2\norm{s(y)-p(x)}^2\le h(y)-h_*.
\end{equation}
\end{lemma}
\begin{proof}
Let $y_*\in\argmin_Y h$ and $u_*=s(y_*)$. By the optimality
condition of \eqref{eq:reduce} and \eqref{eq:schur}, we have
$\ip{G_y(u_*,y_*)}{y-y_*}\le0$ for any $y\in Y$. It follows from
the concavity of $G(u_*,\cdot)$ and the definition of $s$ that
\[
 G_x(u_*,y)\le G_x(u_*,y_*)\le G_x(u,y_*)
 \quad\text{for all }(u,y)\in\R^{d_x}\times Y.
\]
Hence $u_*=p(x)$ and $G_x(u_*,y_*)=E_L(x)=-h_*$. Moreover, by the
$L$-strong convexity of $G_x(\cdot,y)$ and the optimality of $s(y)$,
we obtain
\[
 \tfrac L2\norm{s(y)-p(x)}^2
 \le G_x(p(x),y)-G_x(s(y),y)\le E_L(x)+h(y).
\]
\end{proof}

By the triangle inequality and \eqref{eq:recover},
\begin{equation}\label{eq:point-error}
 \norm{\hh p-p(x)}
 \le \norm{\hh p-s(\hh y)}+\sqrt{2(h(\hh y)-h_*)/L}.
\end{equation}
To bound each term by $\eps/(16L)$, we impose
\begin{equation}\label{eq:outer-accuracy}
 h(\hh y)-h_*\le\eta:=\frac{\eps^2}{512L},\qquad
 \norm{\hh p-s(\hh y)}\le\tau_{\rm out}:=\frac{\eps}{16L}.
\end{equation}

\paragraph{Evaluation of the reduced derivatives}
We first give a bound on the distance from $x$ to $s(y)$.
Assume $E_L(x)\le E_L(x_0)$, as verified in \cref{th:outer}.
For any $y_*\in\argmin_Y h$, we have $s(y_*)=p(x)$ and
$L\norm{x-p(x)}^2=E_L(x)-\Phi(p(x))\le\Delta$. Thus \cref{lem:reduction}
gives
\begin{equation}\label{eq:radius}
 \norm{x-s(y)}\le\norm{x-p(x)}+\norm{y-y_*}
 \le \sqrt{\Delta/L}+D=:R.
\end{equation}
For a target distance $\tau>0$, let
$N(\tau)=\max\{0,\lceil\log(R/\tau)/\log(3/2)\rceil\}$ and compute
\begin{equation}\label{eq:primal-gd}
 u_0=x,\qquad
 u_{j+1}=u_j-\frac{1}{3L}\nabla_uG_x(u_j,y)=u_j-\frac{f_u(u_j,y)+2L(u_j-x)}{3L}
 \quad (0\le j<N(\tau)).
\end{equation}
In Step~2 the evaluation points occur in the order $c_1,z_1,c_2,z_2,\ldots$,
omitting $z_t$ if the stopping test succeeds. At $c_1$ use
\eqref{eq:primal-gd}. At each subsequent point $y$ start from the
last accepted primal iterate and take four Newton steps
\begin{equation}\label{eq:newton}
 u^+=u-G_{uu}(u,y)^{-1}G_u(u,y).
\end{equation}
Accept the result if $\norm{G_u(u,y)}\le L\tau$. Otherwise use
\eqref{eq:primal-gd} from $x$. Denote the resulting point by
$u_x(y;\tau)$ and store it for the next evaluation at the same
center. We suppress the dependence on the previous iterate.
Substitute it for $s(y)$ in \eqref{eq:schur} to obtain $g(y),H(y)$,
and set $g_t=g(c_t)$, $H_t=H(c_t)$. In Step~3 use only
\eqref{eq:primal-gd} with tolerance $\tau_{\rm out}$ at $\hh y_k$.

\begin{lemma}[Accuracy of the reduced derivatives]\label[lemma]{lem:derivatives}
Under \cref{ass:dual,ass:smooth,ass:gap}, if $E_L(x)\le E_L(x_0)$,
then $\norm{u_x(y;\tau)-s(y)}\le\tau$ for all $y\in Y$.
If \cref{ass:hess} also holds, then
\begin{equation}\label{eq:derivative-errors}
 \norm{g(y)-\nabla h(y)}\le L\tau,\qquad
 \norm{H(y)-\nabla^2h(y)}\le4\rho\tau,\qquad
 0\preceq H(y)\preceq2LI.
\end{equation}
Each evaluation costs at most $N(\tau)+6$ full-Hessian queries,
and at most five when the Newton iterate is accepted.
\end{lemma}
\begin{proof}
Since $LI\preceq G_{uu}\preceq3LI$, the gradient step has
Jacobian spectrum in $[0,2/3]$. By \eqref{eq:radius}, the error
after $N(\tau)$ steps is at most $(2/3)^{N(\tau)}R\le\tau$.
An accepted Newton iterate satisfies the same bound since strong
convexity gives $L\norm{u-s(y)}\le\norm{G_u(u,y)}$.
Apply \cref{ass:smooth}, \eqref{eq:block}, and the block bounds in
\cref{lem:reduction} at $(u_x(y;\tau),y)$ to obtain
\eqref{eq:derivative-errors}. Each step costs one query. The query
for the residual also gives the derivatives if the iterate is
accepted. Otherwise, at most $N(\tau)+1$ additional queries suffice.
\end{proof}

\paragraph{The cubic regularization step}
Set $\gamma=4\sqrt2\rho$ by \cref{lem:reduction}. For a prescribed
derivative error $\delta>0$, use
\begin{equation}\label{eq:model-precision}
 \tau=\frac{\delta}{L+4\rho D}
\end{equation}
at both $c_t$ and $z_t$ in Step~2. Since $H_t\succeq0$ and $\gamma>0$,
the objective of \eqref{eq:cubic} is strictly convex. Its unique
minimizer $z_t$ satisfies
\begin{equation}\label{eq:cubic-opt}
 g_t+H_t d_t+\lambda_t d_t+n_t=0,\qquad
 d_t=z_t-c_t,\quad \lambda_t=\gamma\norm{d_t},\quad n_t\in N_Y(z_t).
\end{equation}
In particular, $n_t$ is determined by $d_t$ and the model coefficients.

\begin{lemma}[Optimality of the cubic step]\label[lemma]{lem:cubic-cost}
Under \cref{ass:dual,ass:smooth,ass:hess,ass:gap}, let $E_L(x)\le E_L(x_0)$.
For any $c_t\in Y$, the solution of \eqref{eq:cubic} satisfies
\begin{equation}\label{eq:contract}
 \norm{\nabla h(z_t)+n_t+\lambda_t d_t}
 \le \tfrac{\lambda_t}{2}\norm{d_t}+\delta,\qquad
 \norm{g(z_t)-\nabla h(z_t)}\le\delta.
\end{equation}
The step, including the evaluation of $g(z_t)$ when needed, uses at most
$2(N(\tau)+6)$ full-Hessian queries.
\end{lemma}
\begin{proof}
By \eqref{eq:cubic-opt}, Taylor's theorem and
\eqref{eq:derivative-errors},
\begin{align*}
 \norm{\nabla h(z_t)+n_t+\lambda_t d_t}
 &\le \norm{\nabla h(z_t)-\nabla h(c_t)-\nabla^2h(c_t)d_t}\\
 &\quad+\norm{\nabla h(c_t)-g_t}+\norm{\nabla^2h(c_t)-H_t}\norm{d_t}\\
 &\le\tfrac{\gamma}{2}\norm{d_t}^2+(L+4\rho D)\tau
 =\tfrac{\lambda_t}{2}\norm{d_t}+\delta.
\end{align*}
The second bound follows from $L\tau\le\delta$. By \cref{lem:derivatives},
evaluating the coefficients at $c_t$ and the gradient at $z_t$ costs at
most $N(\tau)+6$ queries each. The exact minimization in
\eqref{eq:cubic} uses only the coefficients at $c_t$ and the known set $Y$.
\end{proof}

\paragraph{Acceleration and the inner iteration bound}
The coefficient $\lambda_t$ depends on the cubic step, which in turn
depends on the extrapolation point $c_t$. Following the accelerated
proximal extragradient framework \citep{ms,aipe}, we use a prediction
$\ell_t$ to form $c_t$ and adjust the weight after computing $z_t$.

Initialize $w_0=v_0=y_0$, $A_0=0$ and $\ell_1=\gamma D$.
For $t\ge1$, let $a'_t$ be the positive solution of
$2\ell_t(a'_t)^2=A_{t-1}+a'_t$. The extrapolation point is given by
\begin{equation}\label{eq:extrapolate}
 A'_t=A_{t-1}+a'_t,\qquad
 c_t=\frac{A_{t-1}w_{t-1}+a'_t v_{t-1}}{A'_t}.
\end{equation}
In particular, $c_1=y_0$. Set
\begin{equation}\label{eq:precision}
 \lambda_0=\sqrt{\frac{\gamma\eta}{4D}},\qquad
 \delta=\min\left\{\frac{\eta}{96D},
                    \frac{\lambda_0^3}{64D\gamma^2}\right\}.
\end{equation}
If $\lambda_t\le\lambda_0$, take $\hh y_k=z_t$. Indeed, convexity
and \eqref{eq:contract} give
\begin{equation}\label{eq:early}
 h(z_t)-h_*\le D\norm{\nabla h(z_t)+n_t}
 \le D\left(\frac{3\lambda_0^2}{2\gamma}+\delta\right)\le\eta.
\end{equation}
If $\lambda_t>\lambda_0$, evaluate $g(z_t)$ and update
\begin{equation}\label{eq:accelerate}
\begin{aligned}
 (\theta_t,\ell_{t+1})&=
 \begin{cases}
 (1,\ell_t/2),&\lambda_t\le\ell_t,\\
 (\ell_t/\lambda_t,2\ell_t),&\lambda_t>\ell_t,
 \end{cases}
 & a_t&=\theta_t a'_t,\quad A_t=A_{t-1}+a_t,\\
 w_t&=\frac{(1-\theta_t)A_{t-1}w_{t-1}+\theta_t A'_t z_t}{A_t},
 & v_t&=\Pi_Y\big(v_{t-1}-a_t(g(z_t)+n_t)\big).
\end{aligned}
\end{equation}
Both $v_t$ and $w_t$ belong to $Y$ since
$(1-\theta_t)A_{t-1}+\theta_t A'_t=A_t$. Set
\begin{equation}\label{eq:budget}
 T=B+2\left\lceil(160\gamma D^3/\eta)^{2/7}\right\rceil,\qquad
 B=1+\left\lceil\log_2\max\{1,\gamma D/\lambda_0\}\right\rceil.
\end{equation}
If all $T$ updates are taken, return $\hh y_k=w_T$.

\begin{lemma}[Accelerated convergence]\label[lemma]{lem:acc}
Under the hypotheses of \cref{lem:cubic-cost}, let $\eta>0$ and
choose the parameters as in \eqref{eq:model-precision},
\eqref{eq:precision} and \eqref{eq:budget}. Then Step~2 of
\cref{alg:basic} returns $\hh y$ with $h(\hh y)-h_*\le\eta$ in at most
$T=O(1+(\gamma D^3/\eta)^{2/7})$ cubic steps.
\end{lemma}
\begin{proof}
The case $\lambda_t\le\lambda_0$ follows from \eqref{eq:early}.
Otherwise the potential estimate in \cref{app:acc} yields
$h(w_T)-h_*\le160\gamma D^3/((T-B)/2)^{7/2}\le\eta$.
\end{proof}

\begin{proposition}[Query cost of the dual update]\label[proposition]{prop:inner}
Under the hypotheses of \cref{lem:acc}, Step~2 attains a dual gap
of at most $\eta$ in at most $2T(N(\tau)+6)$ full-Hessian queries.
For fixed $L,\rho,D,\Delta$, as $\eta\downarrow0$, the number of
queries is bounded by
\begin{equation}\label{eq:innercount}
 10T+o(T)=O\big((\rho D^3/\eta)^{2/7}\big).
\end{equation}
\end{proposition}
\begin{proof}
The first bound follows from \cref{lem:cubic-cost,lem:acc}.
We prove \eqref{eq:innercount} by showing that only an initial
portion of the dual iterations can require a restart from $x$.
Set $r=\lambda_0/(\gamma D)$ and $m=B+\lceil r^{-3/7}\rceil$.
For $0<r\le1$, \eqref{eq:model-precision}, \eqref{eq:precision}
and \eqref{eq:budget} give
\[
 \eta=4\gamma D^3r^2,\qquad
 \tau=\frac{\gamma D^2 r^3}{64(L+4\rho D)},\qquad
 T=B+2\lceil(40/r^2)^{2/7}\rceil.
\]
The first $m+1$ cubic steps, or all steps if fewer, cost
$O((m+1)\log(1/r))=o(T)$ queries as $r\downarrow0$.

Suppose $m$ updates have been made. By \cref{lem:atrial,lem:apairs}
in \cref{app:acc}, $\gamma D A_m\ge r^{-3/2}/3456$.
For any subsequent step, $\ell_t\ge\lambda_0/2$ since a halving requires
$\ell_t\ge\lambda_t>\lambda_0$. Hence
\[
 \norm{c_t-w_{t-1}}\le D\,\frac{a'_t}{A'_t}
 =\frac{D}{\sqrt{2\ell_t A'_t}}=O(Dr^{1/4}).
\]
Whenever $g(z_t)$ is needed, \cref{lem:atrial} and $P_0\le D^2/2$
give
\[
 \tfrac12\lambda_0 A_m\lambda_t^2
 \le A'_t\min\{\ell_t,\lambda_t\}\lambda_t^2
 =\theta_t A'_t\lambda_t^3\le 2\gamma^2D^2.
\]
Thus $\norm{z_t-c_t}=\lambda_t/\gamma=O(Dr^{1/4})$.
Since $w_t$ lies on the segment joining $w_{t-1}$ and $z_t$,
$\norm{z_t-w_t}\le\norm{z_t-w_{t-1}}=O(Dr^{1/4})$. This also
bounds $\norm{c_{t+1}-z_t}$ by $O(Dr^{1/4})$ whenever $c_{t+1}$
is formed.

It follows from \cref{lem:reduction,lem:derivatives} that after
step $m+1$ each Newton solve starts within $\tau+O(Dr^{1/4})$
of $s(y)$. Integrating $G_{uu}$ on the segment from $s(y)$ to $u$
and using $G_{uu}\succeq LI$ gives
\[
 \norm{u^+-s(y)}\le\frac{\rho}{2L}\norm{u-s(y)}^2.
\]
Four steps raise the initial error to the sixteenth power up to
a constant. The resulting error is $O(r^4)=o(\tau)$, so
$\norm{G_u(u,y)}\le3L\norm{u-s(y)}\le L\tau$ for all sufficiently
small $r$, uniformly in the center and the dimension.
Each remaining cubic step costs at most ten queries, proving
\eqref{eq:innercount}.
\end{proof}

\paragraph{Stopping criterion and outer iteration bound}
Step~4 terminates at $x_k$ if
\begin{equation}\label{eq:outer-stop}
 \norm{\hh g_k}\le 3\eps/4,\qquad \hh g_k=2L(x_k-\hh p_k).
\end{equation}
By \eqref{eq:point-error} and \eqref{eq:outer-accuracy},
$\norm{\hh p_k-p(x_k)}\le\eps/(8L)$.

\begin{lemma}[Descent and stopping criterion]\label[lemma]{lem:descent}
Under \cref{ass:dual,ass:smooth}, suppose
$\norm{\hh p_k-p(x_k)}\le\eps/(8L)$. If Step~4 of \cref{alg:basic}
returns $x_k$, then $\norm{\nabla E_L(x_k)}\le\eps$. Otherwise,
\begin{equation}\label{eq:drop}
 E_L(x_{k+1})\le E_L(x_k)-3\eps^2/(64L).
\end{equation}
\end{lemma}
\begin{proof}
Set $p_k=p(x_k)$. By \cref{lem:env},
\begin{equation}\label{eq:gerr}
 \norm{\hh g_k-\nabla E_L(x_k)}
 =2L\norm{\hh p_k-p_k}\le\eps/4.
\end{equation}
Thus $\norm{\hh g_k}\le3\eps/4$ implies $\norm{\nabla E_L(x_k)}\le\eps$.
If $\norm{\hh g_k}>3\eps/4$, then $\norm{\nabla E_L(x_k)}>\eps/2$.
Using $p_k$ as a trial point in \eqref{eq:env} yields
\begin{align*}
 E_L(x_{k+1})-E_L(x_k)
 &\le L\norm{\hh p_k-p_k}^2-L\norm{x_k-p_k}^2\\
 &=\frac{\norm{\hh g_k-\nabla E_L(x_k)}^2
              -\norm{\nabla E_L(x_k)}^2}{4L}
 \le-\frac{3\eps^2}{64L}.
\end{align*}
\end{proof}

\begin{theorem}[Outer iteration complexity of APCR]\label{th:outer}
Under \cref{ass:dual,ass:smooth,ass:hess,ass:gap}, APCR with the
accuracies in \eqref{eq:outer-accuracy} and the parameters of
\cref{lem:acc} returns an $\eps$-stationary point in at most
$1+64L\Delta/(3\eps^2)$ outer iterations.
\end{theorem}
\begin{proof}
Initially $E_L(x_k)\le E_L(x_0)$. Whenever this holds,
\cref{prop:inner,lem:derivatives} ensure \eqref{eq:outer-accuracy}.
By \eqref{eq:point-error} and \cref{lem:descent}, APCR either
terminates at an $\eps$-stationary point or decreases $E_L$,
preserving the induction hypothesis. After $K$ changes of center,
summing \eqref{eq:drop} gives
\[
 \frac{3K\eps^2}{64L}
 \le\sum_{k=0}^{K-1}\big(E_L(x_k)-E_L(x_{k+1})\big)
 \le\Phi(x_0)-\inf\Phi\le\Delta.
\]
The last stopping test takes one additional iteration.
\end{proof}

\begin{theorem}[Second-order oracle complexity of APCR]\label{th:basic}
Under the assumptions and parameter choices of \cref{th:outer},
APCR finds an $\eps$-stationary point deterministically using
\begin{equation}\label{eq:basic}
 O\left(\frac{L\Delta}{\eps^2}
         \left(\frac{\rho LD^3}{\eps^2}\right)^{2/7}\right)
 =O(\eps^{-18/7})
\end{equation}
full-Hessian queries as $\eps\downarrow0$ for fixed positive
$L,\rho,D,\Delta$. The constant in the first bound is absolute,
and the threshold on $\eps$ may depend on these parameters.
\end{theorem}
\begin{proof}
By \cref{prop:inner}, Step~2 costs at most $10T+o(T)$ queries.
Step~3 costs $N(\tau_{\rm out})=O(\log(1/\eps))=o(T)$ queries.
Substituting $\eta=\eps^2/(512L)$ in \eqref{eq:innercount} and
multiplying by the outer iteration bound in \cref{th:outer}
yields \eqref{eq:basic}.
\end{proof}

\subsection{An inexact APCR algorithm}\label{sec:iapcr}
To avoid forming $H_t$, we propose an inexact APCR (IAPCR)
algorithm. In Step~2, IAPCR uses only \eqref{eq:primal-gd} for
the primal solves and evaluates $g_t$ and $g(z_t)$ by first-order
queries. For $\xi>0$ it computes $z_t\in Y$ and $n_t\in N_Y(z_t)$
satisfying
\begin{equation}\label{eq:ihres}
 \norm{g_t+H_t d_t+\nu_t d_t+n_t}\le\xi,\qquad
 d_t=z_t-c_t,\qquad \nu_t=\gamma\norm{d_t}.
\end{equation}
The normal $n_t$ enters \eqref{eq:accelerate}. To compute it using
HVPs, write $F_t(y)$ for the objective in \eqref{eq:cubic} and let
$d=y-c_t$, $H=f_{uu}+2LI$, $B_t=f_{uy}$, $C=f_{yy}$ at
$(u_x(c_t;\tau),c_t)$. Since $H_t=-C+B_t^\top H^{-1}B_t$,
a direct evaluation of $H_t d$ involves a linear solve.
With $\beta=L/2$, introduce $q\in\R^{d_x}$ and define
\begin{equation}\label{eq:flift}
 \mathcal M_t(y,q)=F_t(y)+\frac{1}{2\beta}
 \norm{q-H^{-1}B_t d}_{H(H-\beta I)}^2,\qquad
 \norm a_P^2=\ip a{Pa}.
\end{equation}

Since $H\succeq LI$ and $\beta=L/2$, the added quadratic
is convex and vanishes at $q=H^{-1}B_t d$. Thus
$\min_q\mathcal M_t(y,q)=F_t(y)$.
Moreover, expanding \eqref{eq:flift} yields
\begin{equation}\label{eq:flift-expanded}
\mathcal M_t(y,q)
={}\ip{g_t}{d}-\frac12\ip{d}{Cd}
+\frac{\gamma}{3}\norm{d}^3
+\frac{1}{2\beta}\norm{Hq-B_t d}^2
-\frac12\ip{q}{Hq}+\ip{q}{B_t d}.
\end{equation}
In particular, the inverse $H^{-1}$ cancels out.
Let $e=Hq-B_t d$ and $p=B_t^\top q-Cd$.
Differentiating \eqref{eq:flift-expanded} gives
\[
 \nabla_y\mathcal M_t
 =g_t+p-\frac{1}{\beta}B_t^\top e+\gamma\norm{d}d,
 \qquad
 \nabla_q\mathcal M_t=\frac{1}{\beta}He-e.
\]
The two HVPs in directions $(q,-d)$ and $(e,0)$ give
$(e-2Lq,p)$ and $(He-2Le,B_t^\top e)$, respectively.
We apply the projected accumulative regularization method
of \cref{lem:far} twice to $\mathcal M_t$ on $K=Y\times\R^{d_x}$,
first from $(c_t,0)$ and then from the first output. In both calls set
\[
 \mathcal L=20L+2\gamma D,\qquad C_0=4+\gamma D/L,\qquad
 \sigma=\min\left\{\mathcal L,\sqrt{\frac{\gamma\xi}{72C_0}}\right\}.
\]
Let $(z_t,q_t)$ and $(n_t,0)$ denote the point and normal returned
by the second call.

\begin{lemma}[Cost of the inexact cubic step]\label[lemma]{lem:fcubic}
Under \cref{ass:dual,ass:smooth}, for $\gamma,\xi>0$ the two calls
yield a pair $(z_t,n_t)$ satisfying
\eqref{eq:ihres} using $O(\sqrt{\mathcal L/\sigma})$ joint HVPs.
For fixed problem parameters, this is $O(1+\xi^{-1/4})$.
\end{lemma}
The proof in \cref{sec:fsolver} uses the growth of the cubic term
to bound the distance to the minimizer after the first call.

In Step~2(b) of \cref{alg:basic}, use this pair in place of the
exact cubic solution, with
\begin{equation}\label{eq:ihparams}
 \mu=\min\left\{\gamma D,
        \left(\frac{\gamma^2\eta}{4096T}\right)^{1/3}\right\},
 \qquad \xi=\frac{\mu^2}{64\gamma}.
\end{equation}
Since a small step alone cannot certify a small residual, use
\begin{equation}\label{eq:ihlambda}
 \lambda_t=\max\{\mu,\nu_t\}
\end{equation}
in the stopping test and in \eqref{eq:accelerate}, together with
the normal $n_t$ from the second call. Steps~1, 3, and 4 are unchanged.

\begin{lemma}[Dual accuracy of IAPCR]\label[lemma]{lem:fdual}
Under the hypotheses and parameter choices of \cref{lem:acc},
with \eqref{eq:ihparams}--\eqref{eq:ihlambda}, Step~2 of IAPCR
returns $\hh y_k$ with $h(\hh y_k)-h_*\le\eta$
within the budget $T$ in \eqref{eq:budget}.
\end{lemma}
We prove this lemma in \cref{sec:facc} by bounding the accumulated
error in the potential over $T$ updates.

\begin{theorem}[Oracle complexity of IAPCR]\label{th:iapcr}
Under the assumptions and parameter choices of \cref{lem:fdual}
with $\eta,\tau_{\rm out}$ as in \eqref{eq:outer-accuracy},
IAPCR returns an $\eps$-stationary point deterministically in at most
$1+64L\Delta/(3\eps^2)$ outer iterations. For fixed positive
$L,\rho,D,\Delta$, each cubic step uses $O(\eps^{-3/7})$ joint HVPs.
The total numbers of HVPs and additional first-order queries satisfy
\[
 N_H=O(\eps^{-3}),\qquad N_g=\Ot(\eps^{-18/7}).
\]
In particular, $\Qc{\mathrm{hv}}{det}=O(\eps^{-3})$.
\end{theorem}
\begin{proof}
By \cref{lem:fdual,lem:derivatives}, the induction in
\cref{th:outer} applies unchanged. Since $T=\Theta(\eps^{-4/7})$,
\eqref{eq:ihparams} gives $\xi=\Theta(\eps^{12/7})$. By
\cref{lem:fcubic}, each of at most $T$ cubic steps per outer
iteration costs $O(\eps^{-3/7})$ HVPs. The primal solves and
gradient evaluations require at most $2T(N(\tau)+1)+N(\tau_{\rm out})$
additional first-order queries per outer iteration. Multiplication
by $O(\eps^{-2})$ gives both bounds. Taking the zero direction
simulates a first-order query with one HVP.
\end{proof}

\section{Lower complexity bounds}\label{sec:lower}
We now show that even randomized algorithms require
$\Omega(\eps^{-18/7})$ full-Hessian queries.

\begin{theorem}[Randomized full-Hessian lower bound]\label{th:lower}
Let $L,\rho,D,\Delta>0$ be fixed and let
$m_0=\min\{L,\sqrt{\rho LD}\}$. There exists an absolute constant
$c>0$ such that, for all sufficiently small $\eps>0$, the randomized
full-Hessian oracle complexity on $\mathcal F(L,\rho,D,\Delta)$ satisfies
\begin{equation}\label{eq:lb}
 \Qc{2}{ran}\ge c\,\Delta m_0^{9/7}\rho^{2/7}D^{6/7}\eps^{-18/7}.
\end{equation}
The same lower bound holds on the subclass of instances for which the
dual Hessian is singular everywhere and the value function is
nondifferentiable at some point with multiple dual maximizers.
\end{theorem}

\begin{remark}
Combining \cref{th:basic,th:lower}, we obtain, for all sufficiently
small $\eps>0$ and absolute constants $c,C>0$,
\[
 c\,\Delta m_0^{9/7}\rho^{2/7}D^{6/7}\eps^{-18/7}
 \le \Qc{2}{ran}\le\Qc{2}{det}
 \le C\,\Delta L^{9/7}\rho^{2/7}D^{6/7}\eps^{-18/7}.
\]
Thus APCR is order optimal in $\eps$. The ratio of the parameter
factors in \eqref{eq:basic} and \eqref{eq:lb} is
\[
 \left(\frac{L}{m_0}\right)^{9/7}
 =\max\left\{1,\left(\frac{L}{\rho D}\right)^{9/14}\right\}.
\]
Thus the leading dependence on the problem parameters also agrees
when $\rho D\ge L$. For $\rho D<L$, a gap remains between the two
bounds.
\end{remark}

\subsection{An outline of the proof}
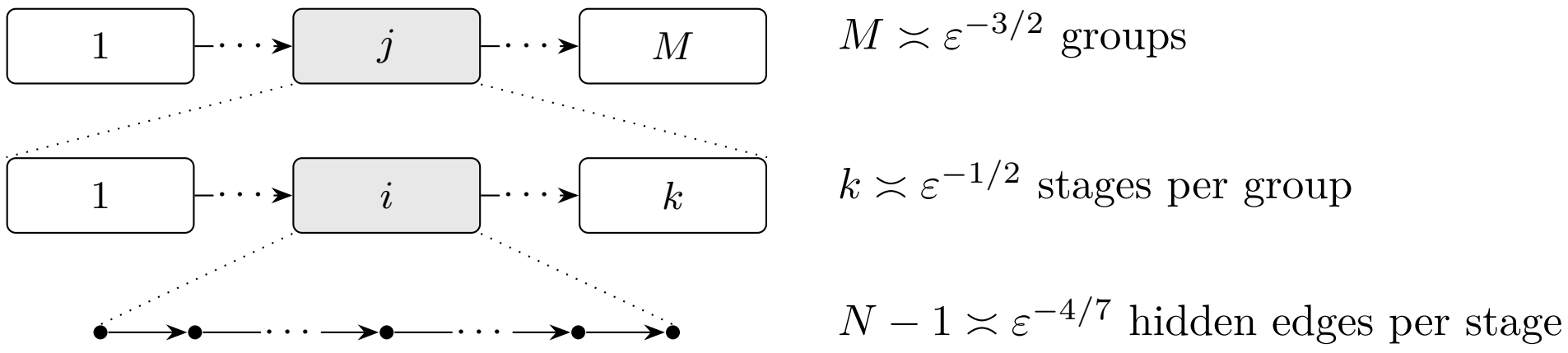
\begin{figure}[ht]
\centering
\begin{tikzpicture}[
    >=Stealth,
    box/.style={
        draw,
        rounded corners=2pt,
        minimum height=6mm,
        minimum width=15mm,
        font=\small},
    dots/.style={
        inner sep=0.5pt,
        font=\small},
    point/.style={
        circle,
        fill=black,
        inner sep=0pt,
        minimum size=3.2pt},
    x=1cm,y=1cm]
\begin{scope}[yshift=-1mm]

\node[box] (a) at (0,0) {$1$};
\node[box,fill=black!9] (b) at (2.3,0) {$j$};
\node[box] (c) at (4.6,0) {$M$};
\node[dots] (d1) at (1.15,0) {$\cdots$};
\node[dots] (d2) at (3.45,0) {$\cdots$};
\draw (a.east)--(d1.west);
\draw[->] (d1.east)--(b.west);
\draw (b.east)--(d2.west);
\draw[->] (d2.east)--(c.west);

\node[box] (s0) at (0,-1.2) {$1$};
\node[box,fill=black!9] (s1) at (2.3,-1.2) {$i$};
\node[box] (s2) at (4.6,-1.2) {$k$};
\node[dots] (d3) at (1.15,-1.2) {$\cdots$};
\node[dots] (d4) at (3.45,-1.2) {$\cdots$};
\draw (s0.east)--(d3.west);
\draw[->] (d3.east)--(s1.west);
\draw (s1.east)--(d4.west);
\draw[->] (d4.east)--(s2.west);
\draw[dotted] (b.south west)--(s0.north west);
\draw[dotted] (b.south east)--(s2.north east);

\node[point] (p0) at (0,-2.3) {};
\node[point] (p1) at (0.76,-2.3) {};
\node[point] (p2) at (2.3,-2.3) {};
\node[point] (p3) at (3.84,-2.3) {};
\node[point] (p4) at (4.6,-2.3) {};
\node[dots] (d5) at (1.53,-2.3) {$\cdots$};
\node[dots] (d6) at (3.07,-2.3) {$\cdots$};
\draw[->] (p0)--(p1);
\draw (p1)--(d5.west);
\draw[->] (d5.east)--(p2);
\draw (p2)--(d6.west);
\draw[->] (d6.east)--(p3);
\draw[->] (p3)--(p4);
\draw[dotted] (s1.south west)--(p0.north);
\draw[dotted] (s1.south east)--(p4.north);
\end{scope}

\node[anchor=west] at (5.8,0)
    {$M\asymp\eps^{-3/2}$ groups};
\node[anchor=west] at (5.8,-1.2)
    {$k\asymp\eps^{-1/2}$ stages per group};
\node[anchor=west] at (5.8,-2.3)
    {$N-1\asymp\eps^{-4/7}$ hidden edges per stage};
\end{tikzpicture}

\caption{Construction used in the proof of \cref{th:lower} for fixed
positive $L,\rho,D,\Delta$. The three rows show the groups, the stages
within a group, and the edges within a stage, respectively. Two
consecutive stages share an endpoint direction. The auxiliary states
reuse the last direction of a group.}
\label{fig:path}
\end{figure}

We build on the chain construction of \citet{zhang} by grouping
the stages to control the dual diameter. We arrange $M$ groups of
$k$ stages in succession (\cref{fig:path}). Each
stage contains $N-1$ edges. We choose $Mk\asymp\eps^{-2}$ and
$N-1\asymp\eps^{-4/7}$. Approximate stationarity forces the output
to have a nonnegligible component along the last direction. With
high probability, the first $j$ replies can be simulated using only
the first $j$ hidden directions.

There are two difficulties in obtaining this many stages on a
bounded dual domain. A fixed smooth profile with value scale $e$
and length scale $s$ requires $e/s\gtrsim\eps$ and $e/s^3\lesssim\rho$.
Hence $e\gtrsim\eps^{3/2}/\sqrt\rho$, leaving room for only
$O(\eps^{-3/2})$ such decreases in the initial gap. Grouping $k$
stages with scales $ke,ks$ preserves $e/s$ and reduces the third
derivative scale to $e/(k^2s^3)$. We represent the intermediate
states by dual variables. To control their total radius, we show
that the derivative conditions select a single active group whenever
the last group is unfinished. This permits all groups to share a
common ball.

\subsection{Construction of a single stage}
Let $u_i$ be a unit vector in the $i$th of $N\ge2$ Euclidean
spaces of equal dimension and put $s_i=\ip{u_i}{w_i}$,
$0\le i<N$. The mixed Hessian block of $-(s_i-s_{i+1})^2/2$
equals $u_i u_{i+1}^\top$ even at the origin. We replace the
quadratic cost by the smooth even convex function $\psi$ constructed
in \cref{lem:brad}, which satisfies
\[
 \psi(t)=0\quad(|t|\le\alpha),\quad
 0\le\psi''\le1,\quad |\psi'(t)-t|\le2\alpha,\qquad
 \alpha=(100\sqrt N)^{-1}.
\]
For connector vectors $a,b$, define
\begin{align}
 \mathcal H(a,b,w)={}&d_N(\norm a^2+\norm b^2)
   +r_N(\ip a{w_0}-\ip b{w_{N-1}})-\frac{\norm w^2}{2N^2}
 \nonumber\\[-2pt]&-\frac{\eta_0}{2N}(\norm{w_0}^2+\norm{w_{N-1}}^2)
   -\sum_{i=0}^{N-2}\psi(s_i-s_{i+1}),\qquad \eta_0=1/100 .
 \label{eq:chain}
\end{align}
The two linear terms in \eqref{eq:chain} couple the endpoint
variables with $a$ and $b$ through known coefficient matrices.
Denote $A=\ip a{u_0}$ and $B=\ip b{u_{N-1}}$. The next lemma shows
that, after maximization over $w$, the directional derivatives at
the two endpoints approximate the corresponding partial derivatives
of $A^2-AB+B^2$.

\begin{lemma}[Properties of the chain]\label[lemma]{lem:chain}
There exist $d_N\in(1/5,1/2]$ and $r_N\in(0,2/\sqrt N)$ such that
$h(a,b):=\max_w\mathcal H(a,b,w)$ satisfies
\[
 \left|\ip{\nabla_a h}{u_0}-(2A-B)\right|\le 1/50,\qquad
 \left|\ip{\nabla_b h}{u_{N-1}}-(-A+2B)\right|\le 1/50.
\]
Moreover, the joint Hessian of $\mathcal H$ is uniformly bounded and
has Lipschitz constant $O(\sqrt N)$. The unconstrained maximizer
$w^*(a,b)$ satisfies $\norm{w^*(a,b)}\le 15N\norm{(a,b)}$.
\end{lemma}

\begin{proof}
The parameters $d_N$ and $r_N$ are chosen so that eliminating
$w$ in the quadratic chain yields the endpoint quadratic
$A^2-AB+B^2$ in the selected directions.
Replacing the quadratic edge cost by $\psi$ changes each
of the two directional derivatives by at most $1/50$.
The detailed calculation and the bounds on the Hessian
and the maximizer are given in \cref{app:chain}.
\end{proof}

To restrict the chain variables to a ball of radius $O(d_w)$, we
scale $w$ by $d_w/N$ and multiply the objective function by $e$.
By \cref{lem:chain}, the Lipschitz constant of the Hessian with
respect to the scaled chain variables is of order at most
$e(N/d_w)^3\sqrt N=eN^{7/2}/d_w^3$. Hence we can choose
$N=\Theta((\rho d_w^3/e)^{2/7})$ while satisfying \cref{ass:hess}.
This estimate determines the number of edges in each stage.

\subsection{Construction of the minimax problem}
Consecutive stages share one direction. The path has
$H=Mk(N-1)$ edges indexed by their left depths $0,\ldots,H-1$.
Fix the common block dimension $d_b$ as in \cref{lem:transcript}.
The direction $u_0=e_1$ is public and $u_1,\ldots,u_H$ are drawn
independently and uniformly from the unit sphere in $\R^{d_b}$.

Let $v_j=u_{jk(N-1)}$ and $T_j=\ip{v_j}{Z(X_j)}$, where $Z$ is a
smooth nonexpansive radial truncation equal to the identity on the ball
of radius $10$ and bounded by $20$. A smooth nondecreasing switch $q$
equals zero on $(-\infty,1/4]$ and one on $[1,\infty)$. The weight of
group $j$ is $A_j=q(T_{j-1})(1-q(T_j)), q(T_0)=1$.

For $k$ a power of two, each group contains $k$ states of weight
one and $\log_2 k$ states of weights $2,4,\ldots,k$ connecting the
last stage to the group variable. Let $z$ collect the weighted
states and connectors, $w$ the chain nodes, and $\mathscr F$ the
function in \eqref{eq:module}. To maximize over $z$, introduce
a primal variable $\xi$ and set
\begin{align}
 \mathcal L(X,\xi;z,w,p,t)
   ={}&\mathscr F(X,z,w)-\tfrac\tau2\norm z^2+\tau\ip{\xi}z
          +g_T(\norm\xi)\nonumber\\
     &+\ip{\xi}p-Rt-\tfrac{\delta_c}2(\norm p^2+t^2),\label{eq:lift}\\
 &\norm z\le4R,\qquad \norm w\le200N,\qquad \norm p\le t\le P.\nonumber
\end{align}
Here $g_T(r)=-\tau r^2/2$ for $r\le T$ and is constant for
$r\ge2T$. Maximizing over $(p,t)$ gives a function of $r=\norm\xi$
with derivative $\min\{P,(r-R)_+/(2\delta_c)\}$, excluding large
$r$ at stationarity. The feasible set is independent of the hidden
directions. \Cref{app:lift} gives the details of the construction.

\begin{proposition}[Terminal direction]\label[proposition]{prop:terminal}
Choose the constants as in \cref{app:lift}, with $C_*$ as in
\cref{lem:growth,lem:cdual} and the radii satisfying \eqref{eq:radchoices}
and $T\ge2R$. Let
$\Psi(X,\xi)=\max_{z,w,p,t}\mathcal L(X,\xi;z,w,p,t)$. The maximizer is
unique, $\Psi(0,0)-\inf\Psi\le C_\Delta Mk$, and
\begin{equation}\label{eq:terminal}
 \max\left\{\max_j\norm{\Psi_{X_j}}/k,\norm{\Psi_\xi}\right\}
 \le 1/100\quad\Longrightarrow\quad T_M\ge1.
\end{equation}
\end{proposition}
\begin{proof}
By \cref{lem:cdual,lem:cgap} the maximizer is unique and the
initial gap is bounded as claimed. Suppose $T_M<1$ and the premise
of \eqref{eq:terminal} holds. At the maximizing variables,
$\Psi_{X_j}=\mathscr F_{X_j}$, so \cref{lem:macro} gives a unique
active group $j_*$ with $q(t_{j_*n})<1$, where $t_{j_*n}$ is its
last state score. By \cref{lem:growth,lem:radial}, the optimality
condition in $z$ and the bound on $\Psi_\xi$ imply
$\norm{\mathscr F_z}=\tau\norm{z-\xi}\le1/100$.

Since each state enters $z$ as $\sqrt{e_i}S_{ji}$ with $e_i\ge1$,
$\norm{\mathscr F_{S_{j_*i}}}/e_i\le\norm{\mathscr F_z}$ and
$\norm{\mathscr F_\nu}\le\norm{\mathscr F_z}$ for the connectors $\nu$.
Thus \cref{lem:micro} yields $t_{j_*n}\ge1$, a contradiction.
\end{proof}

\subsection{Proof of the randomized lower bound}
The algorithm's private seed is independent of the instance and
takes values in a standard Borel space. Query, stopping, and output
rules are Borel measurable on all finite histories.

\begin{proof}[Proof of \cref{th:lower}]
\emph{Step 1. Construction of an instance in $\mathcal F(L,\rho,D,\Delta)$.}
Choose the absolute constants as in \cref{app:scaling}. For
$m=c_0m_0$ and $q_*=\sqrt{\rho\eps}$, take
\begin{align*}
 e&=K_0\eps^2/m,\qquad s=e/(h_0\eps),\qquad
 k=2^{\lceil\log_2(m/q_*)\rceil},\\
 M&=\left\lfloor\frac{\Delta}{C_\Delta ke}\right\rfloor,\qquad
 N\asymp(\rho D^3/e)^{2/7}.
\end{align*}
Take $x_0=0$, $y_0=0$, $x=(ksX,s\xi)$, and scale the dual variables
as in \eqref{eq:scales}. By \cref{lem:fhess,lem:fcon,lem:cgap},
$f=e\mathcal L\in\mathcal F(L,\rho,D,\Delta)$ for sufficiently small
$\eps$. Uniqueness of the maximizer and Danskin's theorem give
differentiability of $\Phi(x)=e\Psi(X,\xi)$.

\emph{Step 2. A necessary condition for $\eps$-stationarity.}
Let $\bar x$ be any $\eps$-stationary point and set $x^+=p(\bar x)$.
Denote the corresponding normalized variables by $(\bar X,\bar\xi)$
and $(X^+,\xi^+)$, respectively. By \eqref{eq:transfer} and the
chain rule, at $(X^+,\xi^+)$ we have
\[
 \max\left\{\max_j\frac{\norm{\Psi_{X_j}}}{k},\norm{\Psi_\xi}\right\}
 \le\frac{s}{e}\norm{\nabla\Phi(x^+)}\le\frac1{h_0}.
\]
Since $h_0\ge200$, \cref{prop:terminal} applies. By
nonexpansiveness of $Z$ and $\eps/(2Lks)=h_0m/(2K_0Lk)\le1/8$,
\begin{equation}\label{eq:output-score}
 \ip{u_H}{Z(\bar X_M)}
 \ge T_M(X^+)-\frac{\norm{\bar x-x^+}}{ks}
 \ge 1-\frac{\eps}{2Lks}\ge\frac34.
\end{equation}
Thus $Z(\bar X_M)/20$ lies in the unit ball and has inner product
at least $3/80$ with $u_H$, even if $\bar x$ was never queried.

\emph{Step 3. A lower bound on the number of oracle calls.}
By \cref{lem:transcript}, if the algorithm makes at most $H/2$
full-Hessian queries, the probability of \eqref{eq:output-score} is
at most $1/6$, where the probability is taken over both the instance
and the random seed. Hence there exists a fixed instance on which the
success probability is less than $2/3$. Since $Mk\asymp\Delta/e$,
we obtain
\begin{align*}
 \Qc{2}{ran}&\gtrsim Mk(N-1)
 \asymp\frac{\Delta}{e}\left(\frac{\rho D^3}{e}\right)^{2/7}\\
 &\asymp\Delta m_0^{9/7}\rho^{2/7}D^{6/7}\eps^{-18/7}.
\end{align*}

\emph{Step 4. The case of nonunique maximizers.}
Use the construction with diameter $D/2$ and add $(L/2)vb$ with
$v\in\R$, $|b|\le D/8$, initialized at zero. This independent block
has Hessian norm $L/2$ and constant Hessian, so the block diagonal
Hessian preserves both smoothness bounds. The product diameter is
at most $\sqrt{(D/2)^2+(D/4)^2}<D$. The added value $(LD/16)|v|$
preserves the initial gap and is nonsmooth at zero, where every $b$
is optimal. The dual Hessian is singular everywhere. The new block
can be simulated without queries, and separability of the augmented
envelope gives $\norm{\nabla E_L(x)}\le\norm{\nabla\widetilde E_L(x,v)}$.
Replacing $D$ by $D/2$ reduces $m_0$ by at most a factor $\sqrt2$,
so only the absolute constant changes.
\end{proof}

\subsection{Comparison of the three oracle complexities}
The scaled chain has Hessian norm $O(eN^2/d_w^2)$ and Hessian
Lipschitz constant $O(eN^{7/2}/d_w^3)$. Without a bound on the
latter, $N$ can increase from order $\eps^{-4/7}$ to order
$\eps^{-1}$. For HVPs the longer chain is possible even with a
fixed bound. The quadratic edges in \cref{sec:dhvp} have constant
Hessians. A full Hessian reveals every rotation, while one HVP
gives only a bounded number of matrix actions per edge.

\begin{theorem}[Optimal oracle complexities]\label{th:separation}
Fix $L,\rho,D,\Delta>0$. For both deterministic and randomized
algorithms, the oracle complexities on $\mathcal F(L,\rho,D,\Delta)$
satisfy
\[
 Q_2=\Theta(\eps^{-18/7}),\qquad Q_{\mathrm{hv}}=Q_1=\Theta(\eps^{-3}).
\]
On the class defined by \cref{ass:dual,ass:smooth,ass:gap} alone,
\[
 Q_2=Q_{\mathrm{hv}}=Q_1=\Theta(\eps^{-3}).
\]
\end{theorem}
\begin{proof}
A full Hessian gives every HVP, and the zero direction gives a
first-order reply. Thus $Q_2\le Q_{\mathrm{hv}}\le Q_1$.
By \cref{prop:dfirst}, each proximal point can be approximated
within $\eps/(8L)$ in $O(\eps^{-1})$ first-order calls.
Summing \eqref{eq:drop} as in \cref{th:outer} gives
$Q_1=O(\eps^{-3})$ on both classes.

Under \cref{ass:hess}, \cref{cor:dpath} gives the reverse bound
$\Qc{\mathrm{hv}}{ran}=\Omega(\eps^{-3})$ for HVPs, and
\cref{th:basic,th:lower} give the result for $Q_2$.
Without \cref{ass:hess}, \cref{cor:dnorho} gives
$\Qc{2}{ran}=\Omega(\eps^{-3})$, completing the proof.
\end{proof}

\section{Numerical experiments}\label{sec:experiments}
We compare APCR with GDA \citep{lin}, AGP \citep{agp}, Smoothed
GDA \citep{smoothedgda}, Perturbed Smoothed GDA
\citep{smoothingperturb}, MC-EGM with warm-up \citep{mcegm},
Perturbed Smoothed FOAM \citep{smoothingperturb,kovalevgasnikov},
and Minimax-PPA \citep{linnear}. The dual Hessian is rank deficient
in the synthetic problem and zero in the bicycle demand problem.

\paragraph{Experimental settings}
In both experiments, $d_x=d_y=24$, $Y=\ball(0,1)$, and all
algorithms start at the origin. Following \citet{mcegm}, we report
oracle calls and elapsed time. For all methods,
we stop at the first completed iterate satisfying
\begin{equation}\label{eq:exp-target}
 \mathrm{OS}(x):=\norm{\nabla E_L(x)}=2L\norm{x-p(x)}
 \le 2\times10^{-4}.
\end{equation}
We tune parameters on separate development instances and fix them
for testing. The numerical implementation of APCR uses the full
reduced Hessian and $\gamma=10^{-13}$ in both experiments. These
experiments compare implementations and do not test the four-step
Newton rule or the theoretical choice $\gamma=4\sqrt2\rho$.
For Perturbed Smoothed FOAM and Minimax-PPA we warm-start the inner
iterations and tighten their residual tolerance as the proximal
displacement decreases.

Each gradient or full-Hessian evaluation counts as one call, with
the gradient included in the latter. Timing includes warm-up and
inner iterations and excludes independent evaluations of
$\mathrm{OS}(x)$. We use Python on an Intel Core i5-13500H with
single-threaded linear algebra. All methods meet \eqref{eq:exp-target}
on all 24 instances. \Cref{tab:exp-results} reports medians across
instances. For each instance we first take the median time over 15
runs for APCR, AGP, both Smoothed GDA variants, and MC-EGM with
warm-up, and over three runs for the remaining methods.

\begin{table}[htbp]
\centering
\caption{Median number of oracle calls and elapsed time required to
satisfy \eqref{eq:exp-target} on 20 synthetic instances and four
quarters of the bicycle sharing data. The smallest entry in each
column is in boldface.}\label{tab:exp-results}
\small
\begin{tabular}{@{}lrrrr@{}}
\toprule
& \multicolumn{2}{c}{Synthetic} & \multicolumn{2}{c}{Bike sharing}\\
\cmidrule(lr){2-3}\cmidrule(l){4-5}
Method & Oracle calls & Time (ms) & Oracle calls & Time (ms)\\
\midrule
GDA & 33,500 & 324.203 & 26,713.5 & 227.049\\
AGP & 1,009 & 5.449 & 1,116 & 5.650\\
Smoothed GDA & 2,049 & 12.421 & 835 & 4.794\\
Perturbed Smoothed GDA & 2,059 & 13.524 & 850 & 5.274\\
MC-EGM + warm-up & 1,000 & 15.835 & 4,337 & 65.159\\
\midrule
Perturbed Smoothed FOAM & 6,684 & 132.545 & 15,015.5 & 294.163\\
Minimax-PPA & 4,218.5 & 48.364 & 7,587 & 77.102\\
\midrule
APCR & \textbf{84} & \textbf{2.720} & \textbf{104} & \textbf{3.779}\\
\bottomrule
\end{tabular}
\end{table}

\subsection{A synthetic minimax problem}\label{sec:exp-synthetic}
We first consider the following nonconvex--concave minimax problem
\begin{equation}\label{eq:exp-synthetic}
 \min_x\max_{y\in Y}\;
 R(x)+y^\top(Ax-b)-\tfrac12 y^\top Qy,\qquad
 R(x)=0.03\norm{x}^2+0.005\sum_{i=1}^{24}(1-\cos(4x_i)).
\end{equation}
We set $A=U\diag(s_i)V^\top$ and $Q=U\diag(q_i)U^\top$, where
$U,V$ are orthogonal factors of independent standard Gaussian matrices,
$s_i=0.012^{(i-1)/23}$, and $q_i=0.04s_i^2$ for $i\le8$ and zero
otherwise. We draw $x^\dagger\sim\mathcal N(0,0.02^2I)$ and set
$b=Ax^\dagger+QA^{-\top}\nabla R(x^\dagger)$.
We set $L=(0.18+\sqrt{0.10^2+4})/2$. Note that $R$ is nonconvex
and the rank of $Q$ is eight. However, since $A$ is nonsingular,
the reduced Hessian $Q+A(\nabla^2R(u)+2LI)^{-1}A^\top$ in
\eqref{eq:schur} is positive definite.

\begin{figure}[htbp]
\centering
\includegraphics[width=\linewidth]{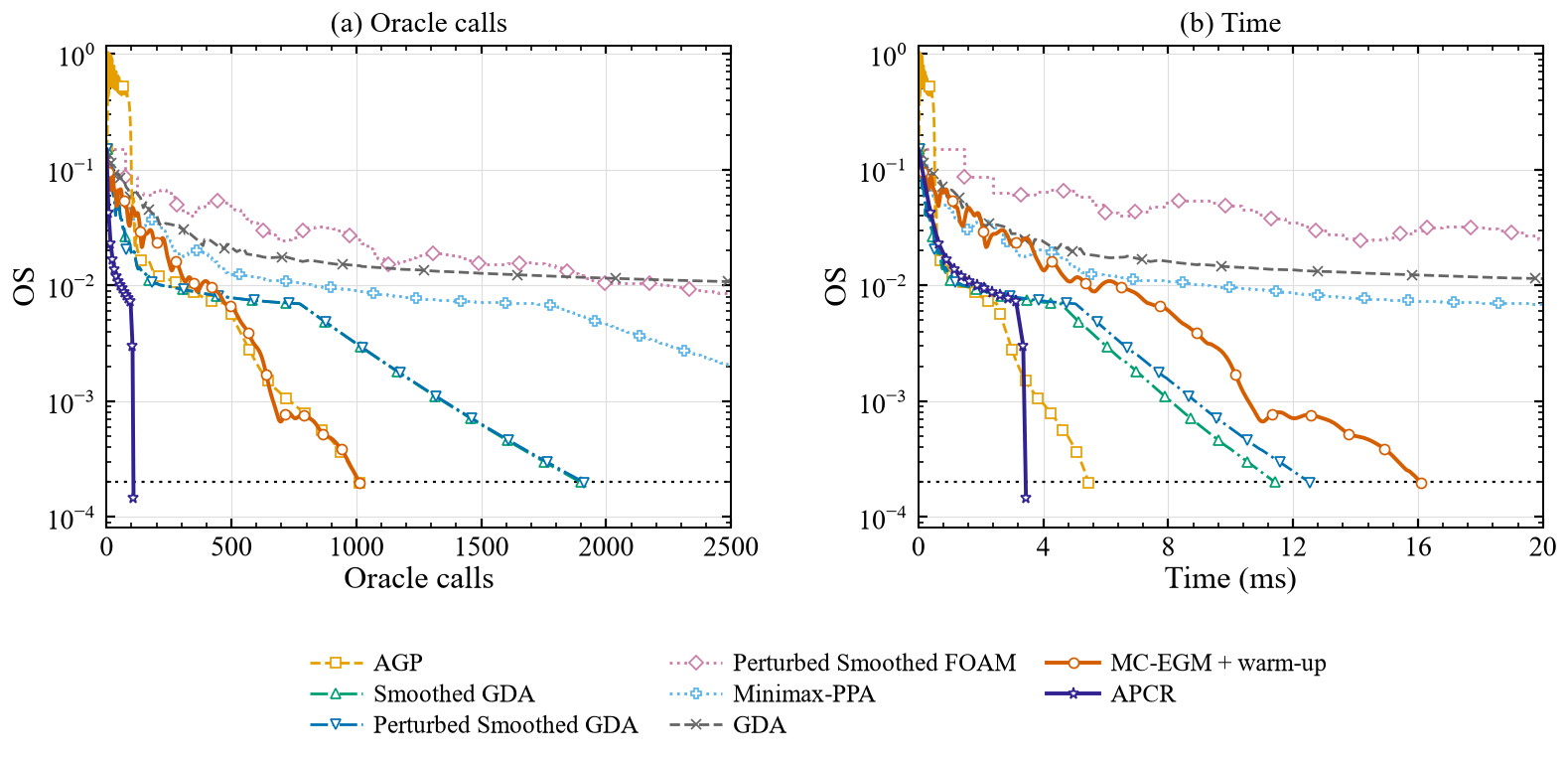}
\caption{Numerical results for \eqref{eq:exp-synthetic} with seed~10.
Panels (a) and (b) show $\mathrm{OS}(x)$ versus the number of oracle
calls and elapsed time, respectively. The dotted line indicates the
tolerance in \eqref{eq:exp-target}. For nested algorithms, the curves
give the values at the last completed outer iterate.}
\label{fig:exp-synthetic}
\end{figure}

\paragraph{Numerical results}
APCR has the shortest elapsed time on all 20 instances. Its median
cost is 84 calls, including 21 full-Hessian queries, and 2.720~ms.
AGP, the fastest first-order method by median time, takes 1,009
calls and 5.449~ms. The median of the instancewise time reductions
relative to AGP is $50.3\%$. \Cref{fig:exp-synthetic} shows the
results for seed~10.

\subsection{Hourly bicycle demand calibration}\label{sec:exp-bike}
We use hourly rental counts from the UCI Bike Sharing data set
\citep{bikesharing}, tuning on 2011 and testing on each quarter of
2012. Within each quarter, let $\bar t_h$ and $\bar t$ denote the
hourly and overall means of $t_i=\log(1+\mathrm{cnt}_i)$, where
$\mathrm{cnt}_i$ is the rental count. With $b_h=(\bar t_h-\bar t)/6$,
we estimate the daily profile by solving
\begin{equation}\label{eq:exp-bike}
 \min_x\max_{y\in Y}\;
 \tfrac{0.025}{2}\norm{x}^2+y^\top W(\tanh x-b),\qquad
 W=\left(0.0004I+0.9996K/\lambda_{\max}(K)\right)^{1/2},
\end{equation}
where $K_{hj}=\exp[-\tfrac12(12\sin(\pi(h-j)/24)/\pi)^2]$.
The periodic kernel $K$ accounts for the dependence between adjacent
hours, including the last hour of one day and the first hour of the
next day. Since $Y$ is the unit ball, maximizing the linear term in
\eqref{eq:exp-bike} over $y$ gives $\norm{W(\tanh x-b)}$. We set
$L=(a+\sqrt{a^2+4})/2$ with $a=0.025+4/(3\sqrt3)$.

\begin{figure}[htbp]
\centering
\includegraphics[width=0.9\linewidth]{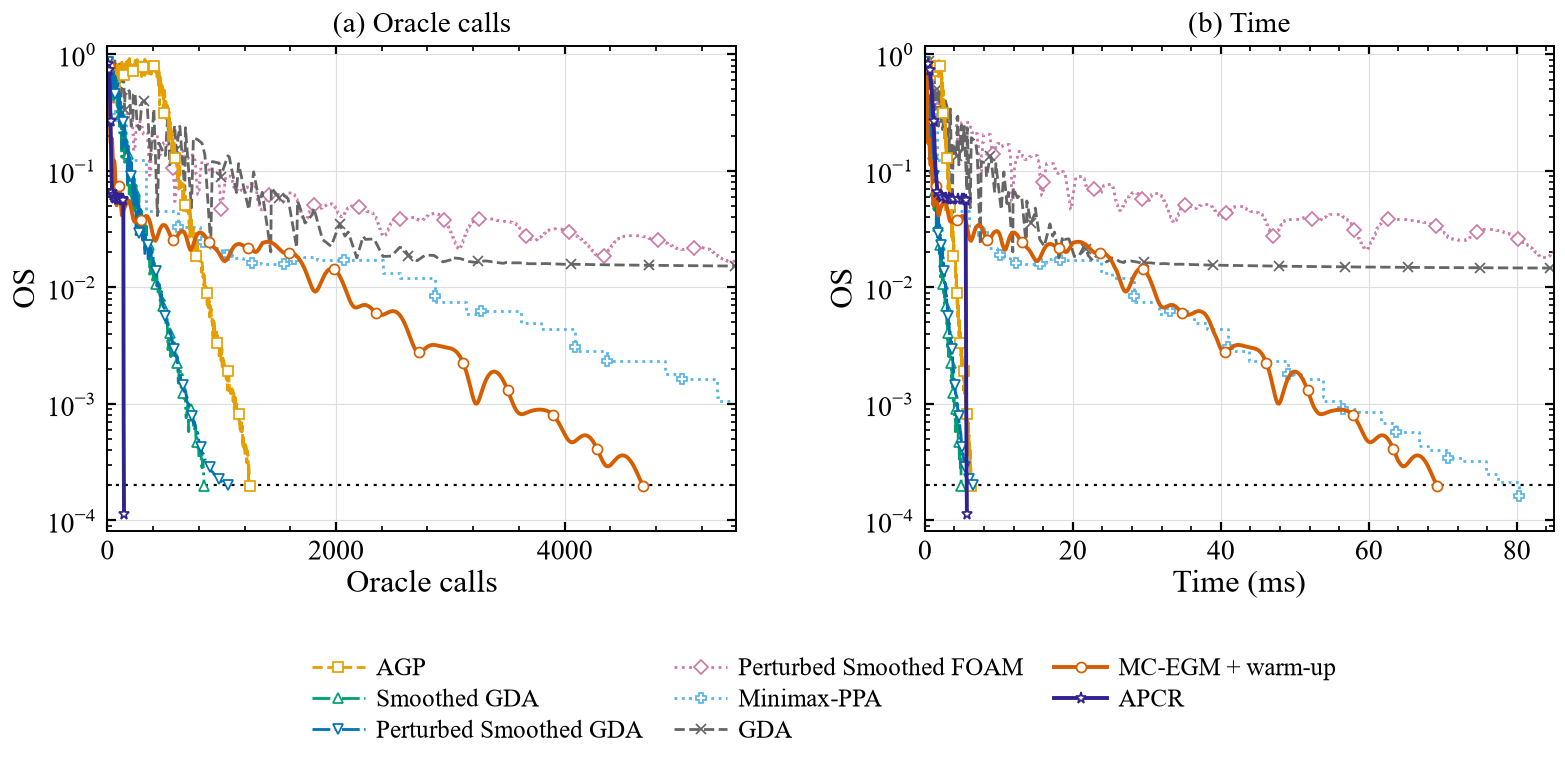}
\caption{Numerical results for \eqref{eq:exp-bike} in the first
quarter of 2012. Panels (a) and (b) show $\mathrm{OS}(x)$ versus the
number of oracle calls and elapsed time, respectively. The dotted
line indicates the tolerance in \eqref{eq:exp-target}.}
\label{fig:exp-bike}
\end{figure}

\paragraph{Numerical results}
APCR uses the fewest queries in all four quarters and takes the
least time in three. Its median time reduction relative to Smoothed
GDA, the fastest first-order method by median time, is $21.2\%$
across quarters. In the first quarter (\cref{fig:exp-bike}), APCR
uses 146 calls, including 42 full-Hessian queries, and takes
5.683~ms. Smoothed GDA uses 848 calls and takes 4.922~ms.

\section{Conclusion}\label{sec:conclusion}
We have proposed APCR for nonconvex--concave minimax problems
without assuming strong concavity in the maximization variable.
For fixed positive problem parameters, APCR finds an
$\eps$-stationary point in $O(\eps^{-18/7})$ full-Hessian queries.
The matching randomized lower bound establishes its order optimality
in $\eps$. With one HVP per query, the optimal complexity remains
$\Theta(\eps^{-3})$. It remains open whether the factor
$(L/(\rho D))^{9/14}$ between the parameter dependences of the
upper and lower bounds can be removed when $\rho D<L$.

\section*{Acknowledgments}
The authors acknowledge the assistance of OpenAI's GPT in developing
the query bound in \cref{prop:inner} and the proofs of the lower
bounds in \cref{sec:lower}.
\begingroup
\raggedbottom
\raggedright
\bibliographystyle{plainnat}
\bibliography{references}

@misc{bikesharing,
 author={Fanaee-T, Hadi},
 title={Bike Sharing},
 howpublished={UCI Machine Learning Repository},
 year={2013},
 doi={10.24432/C5W894},
 url={https://doi.org/10.24432/C5W894}}

@article{agp,
 author={Xu, Zi and Zhang, Huiling and Xu, Yang and Lan, Guanghui},
 title={A unified single-loop alternating gradient projection algorithm for nonconvex--concave and convex--nonconcave minimax problems},
 journal={Mathematical Programming},volume={201},pages={635--706},year={2023},
 doi={10.1007/s10107-022-01919-z}}

@article{df,
 author={Xu, Zi and Wang, Ziqi and Shen, Jingjing and Dai, Yuhong},
 title={Derivative-free alternating projection algorithms for general nonconvex-concave minimax problems},
 journal={SIAM Journal on Optimization},volume={34},pages={1879--1908},year={2024},doi={10.1137/23M1568168}}

@article{tr,
 author={Yao, Tongliang and Xu, Zi},
 title={Two trust region type algorithms for solving nonconvex-strongly concave minimax problems},
 journal={arXiv preprint arXiv:2402.09807},year={2024}}

@article{gr,
 author={Wang, Jun-Lin and Xu, Zi},
 title={Gradient norm regularization second-order algorithms for solving nonconvex-strongly concave minimax problems},
 journal={arXiv preprint arXiv:2411.15769v2},year={2025}}

@article{lf,
 author={Wang, Junlin and Xu, Zi and Zhang, Huiling},
 title={A fully parameter-free second-order algorithm for convex-concave minimax problems},
 journal={arXiv preprint arXiv:2407.03571v2},year={2025}}

@inproceedings{lin,
 author={Lin, Tianyi and Jin, Chi and Jordan, Michael I.},
 title={On gradient descent ascent for nonconvex-concave minimax problems},
 booktitle={International Conference on Machine Learning},series={Proceedings of Machine Learning Research},
 volume={119},pages={6083--6093},year={2020}}

@article{pan,
 author={Pan, Siyu and Zheng, Taoli and Li, Jiajin},
 title={Optimal deterministic first-order oracle complexity for nonconvex-concave minimax optimization},
 journal={arXiv preprint arXiv:2609.14235},year={2026}}

@article{wu,
 author={Wu, Wendao and Zhang, Haihan and Chen, Qian and Zhang, Chenheng and Zheng, Chunyuan and Fang, Cong and Li, Haoxuan and Lin, Zhouchen},
 title={Matching randomized bounds for finite-sum nonconvex--concave optimization},
 journal={arXiv preprint arXiv:2610.16991v2},year={2026}}

@article{zhang,
 author={Zhang, Fangqing and Zhang, Haihan and Wu, Wendao and Zhang, Chenheng and Zheng, Chunyuan and Fang, Cong and Li, Haoxuan and Lin, Zhouchen},
 title={Matching full-{H}essian oracle complexity for nonconvex--strongly-concave minimax optimization},
 journal={arXiv preprint arXiv:2610.16771v2},year={2026}}

@inproceedings{mcn,
 author={Luo, Luo and Li, Yujun and Chen, Cheng},
 title={Finding second-order stationary points in nonconvex-strongly-concave minimax optimization},
 booktitle={Advances in Neural Information Processing Systems},volume={35},
 pages={36667--36679},doi={10.52202/068431-2657},year={2022}}

@article{mirrorprox,
 author={Nemirovski, Arkadi},
 title={Prox-method with rate of convergence {$O(1/t)$} for variational inequalities with {L}ipschitz continuous monotone operators and smooth convex-concave saddle point problems},
 journal={SIAM Journal on Optimization},volume={15},number={1},pages={229--251},year={2004},
 doi={10.1137/S1052623403425629}}

@article{ouyangxu,
 author={Ouyang, Yuyuan and Xu, Yangyang},
 title={Lower complexity bounds of first-order methods for convex-concave bilinear saddle-point problems},
 journal={Mathematical Programming},volume={185},pages={1--35},year={2021},
 doi={10.1007/s10107-019-01420-0},url={https://arxiv.org/abs/1808.02901}}

@inproceedings{garg,
 author={Garg, Ankit and Kothari, Robin and Netrapalli, Praneeth and Sherif, Suhail},
 title={Near-optimal lower bounds for convex optimization for all orders of smoothness},
 booktitle={Advances in Neural Information Processing Systems},volume={34},year={2021},
 url={https://arxiv.org/abs/2112.01118}}

@inproceedings{aipe,
 author={Chen, Lesi and Liu, Chengchang and Luo, Luo and Zhang, Jingzhao},
 title={Solving convex-concave problems with {$\mathcal{O}(\epsilon^{-4/7})$} second-order oracle complexity},
 booktitle={Conference on Learning Theory},series={Proceedings of Machine Learning Research},volume={291},pages={952--982},year={2025}}

@article{cdhs,
 author={Carmon, Yair and Duchi, John C. and Hinder, Oliver and Sidford, Aaron},
 title={Lower bounds for finding stationary points {I}},
 journal={Mathematical Programming},volume={184},pages={71--120},year={2020},doi={10.1007/s10107-019-01406-y}}

@article{ms,
 author={Monteiro, Renato D. C. and Svaiter, Benar F.},
 title={An accelerated hybrid proximal extragradient method for convex optimization and its implications to second-order methods},
 journal={SIAM Journal on Optimization},volume={23},pages={1092--1125},year={2013},doi={10.1137/110833786}}

@article{davis,
 author={Davis, Damek and Drusvyatskiy, Dmitriy},
 title={Stochastic model-based minimization of weakly convex functions},
 journal={SIAM Journal on Optimization},volume={29},pages={207--239},year={2019}}

@inproceedings{thekumparampil,
 author={Thekumparampil, Kiran Koshy and Jain, Prateek and Netrapalli, Praneeth and Oh, Sewoong},
 title={Efficient algorithms for smooth minimax optimization},
 booktitle={Advances in Neural Information Processing Systems},volume={32},year={2019},
 url={https://arxiv.org/abs/1907.01543}}

@inproceedings{linnear,
 author={Lin, Tianyi and Jin, Chi and Jordan, Michael I.},
 title={Near-optimal algorithms for minimax optimization},
 booktitle={Proceedings of the Thirty Third Conference on Learning Theory},
 series={Proceedings of Machine Learning Research},volume={125},pages={2738--2779},year={2020},
 url={https://arxiv.org/abs/2002.02417}}

@article{msvi,
 author={Monteiro, Renato D. C. and Svaiter, Benar F.},
 title={Iteration-complexity of a Newton proximal extragradient method for monotone variational inequalities and inclusion problems},
 journal={SIAM Journal on Optimization},
 volume={22},number={3},pages={914--935},year={2012}}

@article{chenhigher,
 author={Chen, Lesi and Zhang, Xinliang and Liu, Chengchang and Li, Junru and Luo, Luo and Zhang, Jingzhao},
 title={Solving convex-concave problems with {$\tilde{\mathcal{O}}(\epsilon^{-4/(3p+1)})$} {$p$}th-order oracle complexity},
 journal={arXiv preprint arXiv:2604.19462},year={2026}}

@article{zhanghigher,
 author={Zhang, Haihan and Wu, Wendao and Zhang, Chenheng and Fang, Cong and Li, Haoxuan and Lin, Zhouchen},
 title={Matching higher-order oracle complexity for smooth monotone variational inequalities},
 journal={arXiv preprint arXiv:2609.13462},year={2026}}

@article{lihigher,
 author={Li, Yanyi and Zhang, Haihan and Zhang, Chenheng and Wu, Wendao and Zheng, Chunyuan and Fang, Cong and Li, Haoxuan and Lin, Zhouchen},
 title={Near-optimal higher-order oracle complexity for convex-concave minimax optimization},
 journal={arXiv preprint arXiv:2609.28246},year={2026}}

@inproceedings{sagawa,
 author={Sagawa, Shiori and Koh, Pang Wei and Hashimoto, Tatsunori B. and Liang, Percy},
 title={Distributionally Robust Neural Networks for Group Shifts: On the Importance of Regularization for Worst-Case Generalization},
 booktitle={International Conference on Learning Representations},year={2020}}

@inproceedings{mohri,
 author={Mohri, Mehryar and Sivek, Gary and Suresh, Ananda Theertha},
 title={Agnostic Federated Learning},
 booktitle={Proceedings of the 36th International Conference on Machine Learning},
 series={Proceedings of Machine Learning Research},volume={97},pages={4615--4625},year={2019}}

@book{bental,
 author={Ben-Tal, Aharon and El Ghaoui, Laurent and Nemirovski, Arkadi},
 title={Robust Optimization},
 publisher={Princeton University Press},year={2009}}

@inproceedings{madry,
 author={Madry, Aleksander and Makelov, Aleksandar and Schmidt, Ludwig and Tsipras, Dimitris and Vladu, Adrian},
 title={Towards Deep Learning Models Resistant to Adversarial Attacks},
 booktitle={International Conference on Learning Representations},year={2018}}

@article{hsda,
 author={Chen, Jia-Hao and Xu, Zi and Zhang, Hui-Ling},
 title={A homogeneous second-order descent ascent algorithm for nonconvex-strongly concave minimax problems},
 journal={arXiv preprint arXiv:2602.14058},year={2026}}

@article{mcegm,
 author={Zhang, Minhao and Xu, Zi and So, Anthony Man-Cho},
 title={A single-loop method with optimal leading-order oracle complexity for optimization and game stationarity in nonconvex--concave minimax optimization},
 journal={arXiv preprint arXiv:2609.17973},year={2026}}

@article{lanouyangzhang,
 author={Lan, Guanghui and Ouyang, Yuyuan and Zhang, Zhe},
 title={Optimal and parameter-free gradient minimization methods for convex and nonconvex optimization},
 journal={Mathematical Programming},year={2026},
 doi={10.1007/s10107-026-02352-2}}

@inproceedings{sadiev,
 author={Sadiev, Abdurakhmon and Beznosikov, Aleksandr and Dvurechensky, Pavel and Gasnikov, Alexander},
 title={Zeroth-order algorithms for smooth saddle-point problems},
 booktitle={Mathematical Optimization Theory and Operations Research: Recent Trends},
 series={Communications in Computer and Information Science},volume={1476},
 pages={71--85},year={2021},doi={10.1007/978-3-030-86433-0_5},
 url={https://arxiv.org/abs/2009.09908}}

@inproceedings{kovalevgasnikov,
 author={Kovalev, Dmitry and Gasnikov, Alexander},
 title={The first optimal algorithm for smooth and strongly-convex-strongly-concave minimax optimization},
 booktitle={Advances in Neural Information Processing Systems},volume={35},year={2022},
 url={https://arxiv.org/abs/2205.05653}}

@article{perseus,
 author={Lin, Tianyi and Jordan, Michael I.},
 title={Perseus: A simple and optimal high-order method for variational inequalities},
 journal={arXiv preprint arXiv:2205.03202},year={2022},
 url={https://arxiv.org/abs/2205.03202}}

@inproceedings{zhangyang,
 author={Zhang, Siqi and Yang, Junchi and Guzm\'{a}n, Crist\'{o}bal and Kiyavash, Negar and He, Niao},
 title={The complexity of nonconvex-strongly-concave minimax optimization},
 booktitle={Proceedings of the Thirty-Seventh Conference on Uncertainty in Artificial Intelligence},
 series={Proceedings of Machine Learning Research},volume={161},pages={482--492},year={2021},
 url={https://proceedings.mlr.press/v161/zhang21c.html}}

@article{cubiclocal,
 author={Chen, Ziyi and Hu, Zhengyang and Li, Qunwei and Wang, Zhe and Zhou, Yi},
 title={A cubic regularization approach for finding local minimax points in nonconvex minimax optimization},
 journal={Transactions on Machine Learning Research},year={2023},
 url={https://arxiv.org/abs/2110.07098}}

@article{ecrn,
 author={Zhou, Qihao and Chen, Lesi and Luo, Luo and Liu, Chengchang},
 title={Envelope cubic regularized {N}ewton method for nonconvex-strongly-concave minimax optimization},
 journal={arXiv preprint arXiv:2610.20345},year={2026},
 url={https://arxiv.org/abs/2610.20345}}

@inproceedings{smoothedgda,
 author={Zhang, Jiawei and Xiao, Peijun and Sun, Ruoyu and Luo, Zhi-Quan},
 title={A single-loop smoothed gradient descent-ascent algorithm for nonconvex-concave min-max problems},
 booktitle={Advances in Neural Information Processing Systems},volume={33},year={2020},
 url={https://arxiv.org/abs/2010.15768}}

@article{newtonminimax,
 author={Zhang, Guojun and Wu, Kaiwen and Poupart, Pascal and Yu, Yaoliang},
 title={Newton-type methods for minimax optimization},
 journal={arXiv preprint arXiv:2006.14592},year={2020},
 url={https://arxiv.org/abs/2006.14592}}

@article{cartiscomposite,
 author={Cartis, Coralia and Gould, Nicholas I. M. and Toint, Philippe L.},
 title={Strong evaluation complexity bounds for arbitrary-order optimization of nonconvex nonsmooth composite functions},
 journal={arXiv preprint arXiv:2001.10802},year={2020},
 url={https://arxiv.org/abs/2001.10802}}

@article{smoothingperturb,
 author={Li, Jiajin and Nagarajan, Mahesh and Pan, Siyu and Zhang, Nanxi},
 title={Smoothing meets perturbation: Unified and tight analysis for nonconvex-concave minimax optimization},
 journal={arXiv preprint arXiv:2602.14185},year={2026},
 url={https://arxiv.org/abs/2602.14185}}
\endgroup
\clearpage
\appendix
\section{Proof of the accelerated convergence bound}\label[appendix]{app:acc}
Fix a center $x$, take $y_*\in\argmin_Y h$, and let $h_*=h(y_*)$.
For each completed update define
\[
 r_t=g(z_t)+n_t,\qquad
 P_t=A_t(h(w_t)-h_*)+\tfrac12\norm{v_t-y_*}^2.
\]
Here $P_0=\norm{v_0-y_*}^2/2\le D^2/2$. An update is made only if
$\lambda_t>\lambda_0$.

\begin{lemma}[Decrease in the potential function]\label[lemma]{lem:atrial}
Each update in \eqref{eq:accelerate} satisfies
\[
P_t-P_{t-1}\le-\theta_t A'_t\lambda_t^3/(4\gamma^2).
\]
\end{lemma}
\begin{proof}
Since $\delta\le\eta/(96D)=\lambda_0^2/(24\gamma)$ and
$\lambda_t\norm{d_t}=\lambda_t^2/\gamma$, \eqref{eq:contract} and
\eqref{eq:precision} give
\[
 \norm{r_t+\lambda_t d_t}\le\tfrac12\lambda_t\norm{d_t}+2\delta
 \le\tfrac23\lambda_t\norm{d_t},\qquad
 D\delta\le\lambda_t^3/(64\gamma^2).
\]
Since $n_t\in N_Y(z_t)$ and $\norm{g(z_t)-\nabla h(z_t)}\le\delta$,
convexity gives $h(z_t)-h(y)\le\ip{r_t}{z_t-y}+D\delta$ for $y\in Y$.
By \eqref{eq:extrapolate},
$A_{t-1}(z_t-w_{t-1})+a'_t(z_t-y_*)=A'_t d_t+a'_t(v_{t-1}-y_*)$.
Using this identity and convexity at $w_t$, we obtain
\begin{align*}
 &A_t(h(w_t)-h_*)-A_{t-1}(h(w_{t-1})-h_*)\\
 &\quad\le\theta_t[A_{t-1}(h(z_t)-h(w_{t-1}))+a'_t(h(z_t)-h_*)]\\
 &\quad\le\theta_t A'_t\ip{r_t}{d_t}+a_t\ip{r_t}{v_{t-1}-y_*}+\theta_t A'_t D\delta.
\end{align*}
Nonexpansiveness of $\Pi_Y$ gives
\[
 \tfrac12(\norm{v_t-y_*}^2-\norm{v_{t-1}-y_*}^2)
 \le-a_t\ip{r_t}{v_{t-1}-y_*}+\tfrac12 a_t^2\norm{r_t}^2.
\]
Adding the two inequalities and using
$a_t^2/(\theta_t A'_t)=\theta_t/(2\ell_t)\le1/(2\lambda_t)$, we obtain
\begin{align*}
 \frac{P_t-P_{t-1}}{\theta_t A'_t}
 &\le \ip{r_t}{d_t}+\frac{a_t^2}{2\theta_t A'_t}\norm{r_t}^2+D\delta\\
 &\le\frac{\norm{r_t+\lambda_t d_t}^2-\lambda_t^2\norm{d_t}^2}{2\lambda_t}
          +D\delta
 \le -\frac{\lambda_t^3}{4\gamma^2}.
\end{align*}
\end{proof}

\begin{lemma}[Growth of the accumulated weight]\label[lemma]{lem:apairs}
Suppose that $m>B$ updates in \eqref{eq:accelerate} satisfy
$\lambda_0<\lambda_t\le\gamma D$ and
$\sum_{t=1}^m\theta_t A'_t\lambda_t^3/(4\gamma^2)\le D^2/2$.
Then
\begin{equation}\label{eq:prefix}
 ((m-B)/2)^{7/2}\le27\sqrt{128}\,\gamma D A_m.
\end{equation}
\end{lemma}
\begin{proof}
The integer $\log_2(\gamma D/\ell_t)$ starts at zero and stays
in $[0,B]$ since $\ell_t$ doubles only below $\gamma D$ and halves
only above $\lambda_0$. Match each doubling with the most recent
unmatched halving. At most $B$ halvings remain unmatched, so the
set $\mathcal I$ of matched halvings has size at least $(m-B)/2$.
For a matched pair $i<j$, $\ell_j=\ell_i/2$,
$\lambda_j>\ell_j$, and $A'_j\ge A_i=A'_i=2\ell_i a_i^2$. Thus
\[
 \frac{\theta_j A'_j\lambda_j^3}{4\gamma^2}
 \ge\frac{A_i\ell_i^3}{32\gamma^2}
 =\frac{A_i^4}{256\gamma^2 a_i^6}.
\]
Summing over distinct $j$ and applying H\"older's inequality gives
\[
 |\mathcal I|
 \le\left(\sum_{i\in\mathcal I}\frac{A_i^4}{a_i^6}\right)^{1/7}
    \left(\sum_{i\in\mathcal I}\frac{a_i}{A_i^{2/3}}\right)^{6/7}
 \le(128\gamma^2D^2)^{1/7}
    \left(\int_0^{A_m}t^{-2/3}\,dt\right)^{6/7}.
\]
Evaluating the integral yields \eqref{eq:prefix}.
\end{proof}

\begin{proof}[Completion of the proof of \cref{lem:acc}]
By \cref{lem:atrial}, the sum in \cref{lem:apairs} is bounded by
$P_0-P_m\le D^2/2$ for every completed prefix. If all $T$ updates
are made, \eqref{eq:prefix} and \eqref{eq:budget} imply
\[
 h(w_T)-h_*\le\frac{D^2}{2A_T}
 \le\frac{160\gamma D^3}{((T-B)/2)^{7/2}}\le\eta.
\]
The bound on $T$ follows from $\gamma D/\lambda_0=2\sqrt{\gamma D^3/\eta}$.
\end{proof}

\section{Proof of the properties of the dual chain}\label[appendix]{app:chain}
We first compute the quadratic chain response and then bound the
change in its endpoint derivatives caused by the flat edge costs.

Fix $N\ge2$. Let $T$ denote the forward difference matrix $(Ts)_i=s_i-s_{i+1}$ and
$P_e$ the coordinate projection onto the two endpoints. Define
\[
 U_0=N^{-2}I+T^\top T,\quad U=U_0+(\eta_0/N)P_e,\quad
 \kappa=(U^{-1})_{0,N-1},\quad c_N=(U^{-1})_{00}/\kappa.
\]
Set $r_N=\kappa^{-1/2}$ and $d_N=(2-c_N)/2$.
\begin{lemma}[Endpoint entries of the inverse matrix]\label[lemma]{lem:green}
The endpoint block of $U^{-1}$ is
$\kappa\left(\begin{smallmatrix}c_N&1\\1&c_N\end{smallmatrix}\right)$
with $0.45N<\kappa\le N$ and $1\le c_N<1.56$.
For $z'=U^{-1}e_0$, $\norm{Tz'}_1=(c_N-1)\kappa$.
\end{lemma}
\begin{proof}
For $\theta=2\operatorname{arsinh}(1/(2N))$ the first column of $U_0^{-1}$ is
\[
 z_i=N\,\frac{\cosh((N-i-1/2)\theta)}{\sinh(N\theta)}
       \qquad(0\le i<N).
\]
Indeed, the hyperbolic addition formula gives
\[
 (2+N^{-2})z_i-z_{i-1}-z_{i+1}=0,\qquad
 z_{-1}=z_0+1,\quad z_N=z_{N-1}.
\]
Thus $U_0z=e_0$. Since $z$ is decreasing, $\sum_i z_i=N^2$ and
$N\theta<1$, we have
\[
 \frac N2<\frac{N}{\sinh(1)}<\kappa_0:=z_{N-1}\le N,\qquad
 1\le c_{\rm ref}:=z_0/\kappa_0<\cosh(1).
\]
Let $J$ select the endpoints, so $P_e=J^\top J$.
By reflection symmetry and the resolvent identity,
\[
 K_{\rm ref}=JU_0^{-1}J^\top
 =\kappa_0\begin{pmatrix}c_{\rm ref}&1\\1&c_{\rm ref}\end{pmatrix},
 \qquad JU^{-1}J^\top=K_{\rm ref}(I+\eta_0 K_{\rm ref}/N)^{-1}.
\]
Writing $\omega=\eta_0\kappa_0/N$ gives
\[
 \kappa=\frac{\kappa_0}{(1+\omega(c_{\rm ref}+1))(1+\omega(c_{\rm ref}-1))},
 \qquad c_N=c_{\rm ref}+\omega(c_{\rm ref}^2-1).
\]
Substituting $\omega\le1/100$ and $1\le c_{\rm ref}<\cosh(1)$
yields the stated bounds and hence $1/5<d_N\le1/2$, $r_N<2/\sqrt N$.

By the discrete minimum principle, the first column $z'=U^{-1}e_0$
is positive. Indeed, a negative minimum contradicts the corresponding
row equation. If the minimum is zero, the neighboring entries must
also vanish, which contradicts the first row equation. The last
row gives
$z'_{N-2}=(1+N^{-2}+\eta_0/N)z'_{N-1}$, and the interior equations give
$z'_{i-1}-z'_i=z'_i-z'_{i+1}+N^{-2}z'_i$.
Hence $\norm{Tz'}_1=(c_N-1)\kappa$. The reflected column has the same
variation.
\end{proof}

We next specify the function $\psi$ and derive bounds on the joint
Hessian of $\mathcal H$ and the norm of the maximizing vector.

\begin{lemma}[Regularity of the chain and a bound on the maximizer]\label[lemma]{lem:brad}
For the function $\psi$ constructed below, the joint Hessian of
$\mathcal H$ in \eqref{eq:chain} is uniformly bounded and has
Lipschitz constant $O(\sqrt N)$. For any $\nu=(a,b)$, the maximizer
$w^*$ is unique and satisfies $\norm{w^*}\le15N\norm\nu$.
\end{lemma}
\begin{proof}
Take $\psi(0)=\psi'(0)=0$ and $\psi''(t)=\vartheta((|t|-\alpha)/\alpha)$
where $\vartheta$ is the convolution of the ramp
$\min(1,\max(0,2t-1/2))$ with a smooth probability density supported
on $[-1/4,1/4]$. Its derivative is between zero and two, so in
particular $\Lip(\psi'')\le8/\alpha=800\sqrt N$. These choices
give $\psi=0$ on $[-\alpha,\alpha]$ and
$|t-\psi'(t)|\le\int_0^{|t|}(1-\psi''(u))\,du\le2\alpha$. Let $D$ map $w$ to $Ts$. Since $\norm D\le\norm T\le2$, the
only varying Hessian block $K(w)=-D^\top\diag(\psi''(Dw))D$ satisfies
\begin{align*}
 \norm{K(w)}&\le\norm D^2\le4,\\
 \norm{K(w)-K(w')}&\le\norm D^2\Lip(\psi'')\norm{D(w-w')}_\infty
 \le 8\Lip(\psi'')\norm{w-w'} .
\end{align*}
The remaining blocks are constant with joint norm bounded by
$N^{-2}+\eta_0/N+2d_N+r_N$.
It follows from the term $-\norm w^2/(2N^2)$ in \eqref{eq:chain}
that $\mathcal H(a,b,\cdot)$ is strongly concave and its negative
is coercive. Hence there exists a unique maximizer $w^*$. Comparing
$\mathcal H(a,b,w^*)$ with $\mathcal H(a,b,0)$ and using the
nonnegativity of the edge costs, we obtain
\[
 \frac{\norm{w^*}^2}{2N^2}\le
 \sup_h\left\{r_N\norm\nu\norm h-\frac{\eta_0}{2N}\norm h^2\right\}
 =\frac{Nr_N^2}{2\eta_0}\norm\nu^2.
\]
Since $Nr_N^2/\eta_0<100/0.45<225$, the desired bound follows.
Summing the squared bounds over all stages gives the same estimate
for the vector obtained by concatenating the maximizers.

\end{proof}

\begin{proof}[Proof of \cref{lem:chain}]
In view of \cref{lem:green,lem:brad}, it remains to estimate the
errors in the two directional derivatives. We first consider the
quadratic chain. The optimal coordinates along the directions $u_i$
are given by
$\bar s=r_N U^{-1}(Ae_0-Be_{N-1})$. The optimized parallel contribution is
\[
 d_N(A^2+B^2)+\tfrac12r_N^2\kappa[c_N(A^2+B^2)-2AB]
 =A^2-AB+B^2 .
\]
Indeed, in the decomposition $w_i=s_i u_i+w_i^\perp$, the optimized
orthogonal terms depend only on $a-Au_0$ and $b-Bu_{N-1}$. They
contribute zero to the two directional derivatives.

For the modified edges, the optimality condition gives
\[
 Us=r_N(Ae_0-Be_{N-1})+T^\top e,\qquad
 e=Ts-\psi'(Ts),\qquad \norm e_\infty\le2\alpha.
\]
By uniqueness of the maximizer, the error in either endpoint
derivative, for $j\in\{0,N-1\}$, is
\begin{align*}
 r_N|s_j-\bar s_j|
 &=r_N|\ip{TU^{-1}e_j}e|
 \le r_N\norm{TU^{-1}e_j}_1\norm e_\infty\\
 &\le2\alpha(c_N-1)\sqrt\kappa<1/50,
\end{align*}
where the last line follows from \cref{lem:green}.
\end{proof}

\section{Auxiliary results for the grouped construction}\label[appendix]{app:lift}
We specify $\mathscr F$ in \eqref{eq:lift} and prove the estimates
needed for \cref{prop:terminal}. Symbols in the construction are
local to the lower bound.

\subsection{Definition of the states}

Let $q$ be the smooth nondecreasing function introduced in
\cref{sec:lower}. We obtain such a function with $q'\le4$ by
mollifying a linear ramp on $[3/8,7/8]$ with a nonnegative kernel
of radius $1/8$. In this appendix, we define $h$ by $h(0)=0$ and
$h'(t)=1-q(|t|)$. For $r>0$, let $Z_r$ be the radial mapping whose
length at $x$ is $\int_0^{\norm x}[1-q(1/4+3(u/r-1)/4)]\,du$.
Then $Z_r$ is the identity on $\ball(0,r)$, has norm at most $2r$,
and is nonexpansive. We set $Z=Z_{10}$ and $E=Z_{20}$.

To bound the derivatives of $Z_r$ independently of the dimension,
write $Z_r(x)=l(s)u$ for $s=\norm x>0$ and $u=x/s$. Then
\[
 DZ_r=l'(s)uu^\top+\frac{l(s)}s(I-uu^\top),\qquad
 Du[d]=(I-uu^\top)d/s .
\]
Both eigenvalues lie in $[0,1]$ since $0\le l'\le1$ and $l(0)=0$.
For $s\ge r$, $l(s)\le2r$, $|l''|\le3/r$,
$|l'''|\le9\norm{q''}_\infty/(16r^2)$. With $a=l/s$,
$a'=(l'-a)/s$, $a''=(l''-2a')/s$.
Differentiating $Du$ gives $\norm{D^2u}\le3/s^2$, whence
$\norm{D(uu^\top)}\le2/s$ and $\norm{D^2(uu^\top)}\le8/s^2$.
Substitution into $DZ_r=aI+(l'-a)uu^\top$ bounds
$\norm{D^j Z_r}\le C_j r^{1-j}$ for $j=2,3$ uniformly in dimension.
For $g\ge100B$, $B\ge1$, put
$\delta_g=10^{-3}/g$ and
\[
 V_{g,B}(0)=0,\quad
 V_{g,B}'(t)=-q(t/\delta_g)[1-q(t-1)]\{gt+Bq(4t)\}.
\]
Here we use $(g,B)=(10^6,10^4)$ and $(10^{12},10^{10})$,
denoting the corresponding triples by $(\gamma,H_f,V)$ and
$(\gamma_c,H_c,V_c)$.
For $D_g(t)=gt+V'_{g,B}(t)$,
\begin{equation}\label{eq:profile}
 D_g(t)=gt\ (t\le0),\qquad D_g(t)\le10^{-3}\ (t\le1/4),\qquad
 D_g(t)=-B\ (1/4\le t\le1).
\end{equation}
Indeed, $D_g(t)\le gt$ on $[0,\delta_g]$ and
$D_g(t)=-Bq(4t)$ on $[\delta_g,1]$.
The support of $V'$ lies in $[0,2]$, so
$\norm{V'}_\infty\le2g+B$ and $\norm V_\infty\le2(2g+B)\le5g$.

Let $n=k+\log_2 k$, $e_i=1$ for $i\le k$ and $e_{k+r}=2^r$ otherwise.
Thus $\sum_i e_i\le3k$, $e_n=k$ and $e_{i+1}/e_i\le2$.
Write $v_{ji}=u_{((j-1)k+i)(N-1)}$ for $0\le i\le k$ and $v_{ji}=v_j$
for $i>k$. Each of the first $k$ stages has the chain \eqref{eq:chain}
on the corresponding consecutive directions with $\nu_{ji}=(a_{ji},b_{ji})$.
Stage $i\le k$ starts at depth $((j-1)k+i-1)(N-1)$ and ends
$N-1$ edges later. Adjacent stages use distinct node variables at
their common depth. All auxiliary states have depth $jk(N-1)$.
Introduce $S_{ji}$ and set $z=((\sqrt{e_i}S_{ji})_{ji},\nu)$.
Let $t_{ji}=\ip{v_{ji}}{Z(S_{ji})}$. Suppressing $j$ inside a group,
write $q_i=q(t_i)$ and $q_0=1$. Set
\begin{align}
 G_j={}&\sum_{i=1}^n e_i V(t_i)-100\sum_{i=2}^n e_i q_i h(t_{i-1})\nonumber\\
 &-\sum_{i=1}^k q_{i-1}(1-q_i)
 \left[4\ip{v_{j,i-1}}{E(a_i)}+\ip{Z(S_i)}{E(b_i)}\right]\nonumber\\
 &-100\sum_{i=k+1}^n e_i q_{i-1}h(t_i)-100kq_n h(T_j),\label{eq:group}\\
 C(X)={}&k\sum_{j=1}^M\left(\gamma_c\norm{X_j}^2/2+V_c(T_j)\right)
             -100k\sum_{j=2}^M q(T_j)h(T_{j-1}),\nonumber\\
 \mathscr F={}&C(X)+\sum_j A_jG_j+
 \frac\gamma2\sum_{ji} e_i\norm{S_{ji}}^2+\sum_{j,i\le k}\mathcal H_{ji}.
 \label{eq:module}
\end{align}
The bracket in \eqref{eq:group} has modulus at most $(4+20)40=960$.
Using $|h|\le1$ and $\sum_i e_i=3k-2$ yields
\begin{align*}
 |G_j|&\le(5\gamma+200)(3k-2)+(960+100)k<2\cdot10^7k,\\
 |\partial_{T_j}G_j|&=100kq_n|h'(T_j)|\le100k .
\end{align*}

\subsection{Necessary conditions for approximate stationarity}
\begin{lemma}[Location of the first unfinished group]\label[lemma]{lem:macro}
Suppose that $\norm{\mathscr F_{X_j}}\le k/100$ for all $j$ and
$T_M<1$. Then there exists a unique index $j_*$ such that
$A_{j_*}=1$. Moreover, $A_j=0$ for $j\ne j_*$ and $q(t_{j_*n})<1$.
\end{lemma}
\begin{proof}
Write $q_j^X=q(T_j)$ and omit missing neighbors. By the product rule
\begin{align*}
 k^{-1}\mathscr F_{X_j}
 &=\gamma_c X_j+(V_c'(T_j)+r_j)DZ(X_j)^\top v_j,\\
 r_j&=-100[q'(T_j)h(T_{j-1})+q^X_{j+1}h'(T_j)]
       -100 A_jq(t_{jn})h'(T_j)\\
 &\quad +k^{-1}q'(T_j)[-q^X_{j-1}G_j+(1-q^X_{j+1})G_{j+1}].
\end{align*}
The first reverse term is absent at $j=1$ and $q_0^X=1$.
By the bounds on $G_j$ and $q'$, $|r_j|\le10^9$. Hence
\[
 \gamma_c\norm{X_j}\le 1/100+2\gamma_c+H_c+10^9<3\gamma_c .
\]
Thus $DZ(X_j)=I$. If $T_j\in[1/4,1]$, \eqref{eq:profile} gives
$k^{-1}\ip{\mathscr F_{X_j}}{v_j}\le-H_c+10^9<-1/100$,
contradicting the hypothesis.
For $T_j\le1/4$ the derivative along $v_j$, divided by $k$, is
\begin{equation}\label{eq:coarseder}
 D_{\gamma_c}(T_j)-100[\ind_{\{j<M\}}q(T_{j+1})+
                        A_jq(t_{jn})]h'(T_j).
\end{equation}
If $T_j\le-1/4$, the expression in \eqref{eq:coarseder} is at
most $-\gamma_c/4$. If $-1/4<T_j<1/4$, it is at most $10^{-3}-100$
whenever $q(T_{j+1})=1$ or $A_jq(t_{jn})=1$, with the first term
omitted for $j=M$. Both estimates contradict the assumed derivative
bound. Thus a score below $1/4$ cannot be followed by a score above
one. Let $j_*=\min\{j:T_j<1\}$. We have
$A_j=\ind_{\{j=j_*\}}$ and $q(t_{j_*n})<1$, independently of the
values of $z$ and $w$.
\end{proof}

Fix $j=j_*$ and suppress $j$ on the state variables.

\begin{lemma}[Terminal score of the active group]\label[lemma]{lem:micro}
Suppose that $A_{j_*}=1$ and $A_j=0$ for all $j\ne j_*$. If
$\norm{\mathscr F_{S_i}}\le e_i/100$ for every state in group $j_*$,
$\norm{\mathscr F_\nu}\le1/100$, and $w$ maximizes the sum of the
chain objectives over the common ball, then $t_{j_*n}\ge1$.
\end{lemma}
\begin{proof}
Suppose $t_n<1$. We differentiate in the unweighted coordinates $S_i$.

\smallskip\noindent\emph{Step 1. Bound the state derivatives.}
Let $L_i$ denote the bracket in \eqref{eq:group}. Omitting absent
indices, the connector contribution before division by $e_i$ is
\[
 q'(t_i)[q_{i-1}L_i-(1-q_{i+1})L_{i+1}]\nabla t_i
 -q_{i-1}(1-q_i)DZ(S_i)^\top E(b_i).
\]
Using $\norm{DE},\norm{DZ}\le1$, $|L_i|\le960$,
$e_{i+1}\le2e_i$ and $e_n=k$, we obtain
\begin{align*}
 \left\|e_i^{-1}\mathscr F_{S_i}-\gamma S_i-V'(t_i)\nabla t_i\right\|
 &\le 600+(8\cdot960+40)+900+400\\
 &=9620<H_f .
\end{align*}
The four bounds correspond to the reverse, connector, forward and
exit terms of \eqref{eq:group}. Since $|V'|\le2\gamma+H_f$,
the residual bound implies $\norm{S_i}<3$, so $Z(S_i)=S_i$.
For $t_i\in[1/4,1]$, \eqref{eq:profile} would give
$e_i^{-1}\ip{\mathscr F_{S_i}}{v_{ji}}\le-H_f+9620<-1/100$.

\smallskip\noindent\emph{Step 2. Identification of the first state
with $t_i<1/4$.} For any such state, the directional derivative
along $v_{ji}$ divided by $e_i$ is
\begin{align}
 D_\gamma(t_i)&-100\ind_{\{i<n\}}(e_{i+1}/e_i)q_{i+1}h'(t_i)
 \nonumber\\
 &-\ind_{\{i\le k\}}q_{i-1}\ip{v_{ji}}{E(b_i)}
   -100\ind_{\{i>k\}}q_{i-1}h'(t_i).\label{eq:fineder}
\end{align}
The absolute value of the connector term is at most $40$. For
$t_i\le-1/4$, the right-hand side of \eqref{eq:fineder} is at most
$-\gamma/4+40$. For $-1/4<t_i<1/4$, if $q_{i+1}=1$, the same
expression is bounded above by $10^{-3}-100+40<-1/100$ since
$e_{i+1}\ge e_i$. Both cases contradict the residual bound.
Thus $t_n<1/4$ and, starting at $i_*=\min\{i:t_i<1/4\}$,
every subsequent score lies in $(-1/4,1/4)$. If $i_*>k$, then
$q_{i_*-1}=h'(t_{i_*})=1$ and the last term of \eqref{eq:fineder}
is $-100$, again a contradiction. Hence $i_*\le k$.

\smallskip\noindent\emph{Step 3. Remove the shared constraint.}
At $i_*\le k$, orthogonal projection of the derivative yields
$\gamma\norm{P_{v_{ji_*}^\perp} S_{i_*}}\le40+1/100$, so
$\norm{S_{i_*}}<0.251$. Here $|t_{i_*}|<1/4$.
By Step~2, $q_{i-1}(1-q_i)=\ind_{\{i=i_*\}}$ for $1\le i\le k$.
Since $\norm{DE}\le1$, the norm of the contribution of the connector
terms in \eqref{eq:group} to $\mathscr F_\nu$ is at most
$\sqrt{4^2+0.251^2}$.

Denote by $Q(\nu)$ the maximum of the sum of all the chain objectives
over the ball of radius $200N$. The function $Q(\nu)-d_N\norm\nu^2$
is convex since it is the supremum of affine functions of $\nu$.
Taking $w=0$ shows that this function is nonnegative, and its value
at the origin is zero. Moreover, the maximizer $w$ is unique by
strong concavity. Hence
\[
 2d_N\norm\nu^2\le\ip{\nabla Q(\nu)}\nu
 \le(\norm{\mathscr F_\nu}+\sqrt{16+0.251^2})\norm\nu .
\]
It follows that
\[
 \norm\nu\le(2d_N)^{-1}\left(1/100+\sqrt{16+0.251^2}\right)<10.1.
\]
By \cref{lem:chain}, the norm of the unconstrained maximizer is at
most $15N\norm\nu<200N$. Therefore, the ball constraint is inactive
and the connector truncations coincide with the identity. Let
$A=\ip{v_{j,i_*-1}}{a_{i_*}}$, $B=\ip{v_{ji_*}}{b_{i_*}}$, and
$s=t_{i_*}$. Combining the connector residual bound with the
directional derivative estimates in \cref{lem:chain} gives
\[
 |2A-B-4|\le0.03,\qquad |-A+2B-s|\le0.03 .
\]
Adding the first residual to twice the second gives
$|3B-4-2s|\le0.09$. Thus $B\ge(4-1/2-0.09)/3>1$.
At $i_*$ the right side of \eqref{eq:fineder} is at most
$10^{-3}-B<-1/100$, the desired contradiction.
\end{proof}

\subsection{Interiority of the state variables}
After maximizing over $w$, write $B_0=\sum_j A_jG_j$ and
$U(z)=\gamma\sum e_i\norm{S_{ji}}^2/2+Q(\nu)$.
\begin{lemma}[Growth after eliminating the chain]\label[lemma]{lem:growth}
There exists an absolute constant $C_*\ge1$ such that
$0\le U(z)\le C_*\norm z^2/2$. Moreover, if $A_{j_*}=1$ and
$A_j=0$ for $j\ne j_*$, then $b=\nabla U+(B_0)_z$ satisfies
\eqref{eq:bz}.
\end{lemma}
\begin{proof}
Let $J$ extract signed endpoints and let $D(w)$ be the sum of the
convex edge costs. For the unique responses $w_i$ to $\nu_i$,
\[
 n_i=r_NJ^\top\nu_i-N^{-2}w_i-(\eta_0/N)J^\top Jw_i-\nabla D(w_i)
 \in N_{\ball(0,200N)}(w_i).
\]
Let $\Delta w=w_1-w_2$ and $\Delta\nu=\nu_1-\nu_2$. Monotonicity of
the normal cone and of $\nabla D$ gives
\[
0\le\ip{n_1-n_2}{\Delta w} \le r_N\norm{\Delta\nu}\norm{J\Delta w}
       -N^{-2}\norm{\Delta w}^2-(\eta_0/N)\norm{J\Delta w}^2.
\]
Since $\nabla Q(\nu)=2d_N\nu+r_NJw$, we obtain
\[
 \norm{\nabla Q(\nu_1)-\nabla Q(\nu_2)}
 \le (2d_N+Nr_N^2/\eta_0)\norm{\Delta\nu}.
\]
This coefficient is uniformly bounded by \cref{lem:green}.
Now $Q(0)=0$, $\nabla Q(0)=0$ and $Q-d_N\norm\cdot^2$ is convex.
Consequently $0\le U(z)\le C_*\norm z^2/2$ and
$\ip{\nabla U(z)}z\ge c_*\norm z^2$ with $c_*=2/5$.

For the active row the bounds in Step 1 of \cref{lem:micro} and
$\norm{Z(S_i)}\le20$ imply
\[
 \norm{(B_0)_z}^2\le
 (2\gamma+H_f+9620)^2\sum_i e_i+(4^2+20^2)k
 \le[3(2\gamma+H_f+9620)^2+416]k .
\]
Enlarge $C_*$ to dominate the square root of this coefficient.
For $b(z)=\nabla U(z)+(B_0)_z$ we obtain
\begin{equation}\label{eq:bz}
 \norm{b(z)}\le C_*(\norm z+\sqrt k),\quad
 \ip{b(z)}z\ge c_*\norm z^2-C_*\sqrt k\norm z .
\end{equation}
\end{proof}

For the remainder of this appendix, fix $C_*\ge1$, $c_*=2/5$ and impose
\begin{equation}\label{eq:radchoices}
 R_0\ge 16(C_*+1)/c_*,\qquad
 \tau\ge 128(C_*+1)^2/c_*,\qquad \delta_c\tau\le1/100.
\end{equation}
Take $R=R_0\sqrt k$, $T\ge2R$, $P=100\tau T$,
$0<\delta_c\tau\le1/100$. With a smooth cutoff
$\chi$ equal to one on $[0,1]$, zero on $[2,\infty)$, and valued in
$[0,1]$, put $g_T(r)=-\tau\int_0^r u\chi(u/T)\,du$.
\begin{lemma}[Dual curvature of the lift]\label[lemma]{lem:cdual}
If $C_*$ also dominates the $zz$ Hessian norm of $\mathscr F$
and $2Nr_N^2/\eta_0$, the negative dual Hessian dominates
$\diag((\tau/2)I,N^{-2}I,\delta_c I,\delta_c)$.
\end{lemma}
\begin{proof}
For increments $u,v$ in the $z,w$ blocks, the only cross term is at most
\[
 2r_N\norm u\norm{Jv}\le(\eta_0/(2N))\norm{Jv}^2+
                         (2Nr_N^2/\eta_0)\norm u^2 .
\]
Each term of weight $e_i$ in \eqref{eq:group} involves a bounded
number of adjacent blocks with coordinate scales at least
$\sqrt{e_i/2}$. Its second directional derivative is bounded by
$C\sum_{v\text{ in term}}\norm{d_v}^2$. Each block occurs in only
a bounded number of terms, giving a dimension-independent bound on
$\norm{\mathscr F_{zz}}$.
Thus the negative form on $u,v$ is bounded below by
\[
 (\tau-2C_*)\norm u^2+N^{-2}\norm v^2+
             \eta_0\norm{Jv}^2/(2N).
\]
The cone contributes the independent block $\delta_c I$.
\end{proof}

\begin{lemma}[Radial derivative outside the ball of radius $2R$]\label[lemma]{lem:escape}
After eliminating the cone, the derivative along increasing $\norm\xi$
is greater than one for $\norm\xi\ge2R$, uniformly in all feasible
$z,w$. This conclusion only needs $\norm z\le4R$ and the terms
of \eqref{eq:lift} involving $\xi,p,t$.
\end{lemma}
\begin{proof}
Put $r=\norm\xi$. For fixed $\norm p$ the maximum is attained at
$t=\norm p$ with $\ip{\xi}p=rt$. Thus
\[
 H(r)=\max_{0\le t\le P}\{(r-R)t-\delta_ct^2\},\qquad
 H'(r)=\min\{P,(r-R)_+/(2\delta_c)\}.
\]
For $r\ge2R$, \eqref{eq:radchoices} gives
$H'(r)\ge\min\{100\tau T,25\tau r\}$. Hence
\[
 \tau\ip z{\xi/r}+g_T'(r)+H'(r)
 \ge H'(r)-\tau\min\{r,2T\}-4\tau R>1.
\]
\end{proof}

\begin{lemma}[Initial value and global lower bound]\label[lemma]{lem:cgap}
The gap at zero is $O(Mk)$ uniformly in $\tau$ satisfying
\eqref{eq:radchoices}.
\end{lemma}
\begin{proof}
Let $C_b=5\gamma_c+100+2\cdot10^7$. By \eqref{eq:module},
the bounded terms in $C(X)+B_0$ have absolute sum at most $C_bMk$.
For $\norm\xi\le2R$, testing $z=\xi$ and $w=p=t=0$ cancels the
three terms involving $\tau$ and gives $\Psi(X,\xi)\ge-C_bMk$.
By \cref{lem:escape} the bound extends to all $\xi$. At the origin,
\cref{lem:growth} yields
\[
 \Psi(0,0)\le C_bMk+\max_{\norm z\le4R}
       \{U(z)-\tau\norm z^2/2\}\le C_bMk .
\]
Thus we may take $C_\Delta=2C_b$.
\end{proof}

\begin{lemma}[Interiority of the state variables]\label[lemma]{lem:radial}
Let $k\ge1$, let $b(z)$ satisfy \eqref{eq:bz} and assume
\eqref{eq:radchoices} with $R=R_0\sqrt{k}$, $T\ge2R$, $P=100\tau T$.
Suppose $\norm z\le4R$ and
\[
 b(z)+\tau(\xi-z)\in N_{\ball(0,4R)}(z),\qquad
 \norm{\tau z+\nabla_\xi(g_T+H)(\norm\xi)}\le d\le1/100 .
\]
Then $\norm\xi<R$, $\norm z<3R$ and
$\norm{b(z)}=\tau\norm{z-\xi}\le d$.
\end{lemma}
\begin{proof}
Put $r=\norm{\xi}$. If $r\ge2R$, \cref{lem:escape} gives a
component of the residual along $\xi/r$ greater than one, contrary
to its norm bound $d\le1/100$. Hence $r<2R$.
Testing the normal inclusion against the feasible point zero gives
\[
 0\le\ip{b(z)+\tau(\xi-z)}{z}
 \le(\tau r+C_*\sqrt{k})\norm{z}-(\tau-C_*)\norm{z}^2
\]
by \eqref{eq:bz}. Since $\sqrt{k}=R/R_0\le R$ and
$\tau>8C_*$ by \eqref{eq:radchoices}, we obtain
\[
 \norm{z}\le\frac{\tau r+C_*\sqrt{k}}{\tau-C_*}
 <\frac{2\tau+C_*}{\tau-C_*}R<3R .
\]
The first inequality also holds for $z=0$. The normal cone at $z$
is therefore trivial. Moreover $r<2R\le T$, so the gradient of
$g_T(\norm{\xi})$ is $-\tau\xi$. The two hypotheses now give
\[
 \tau(z-\xi)=b(z),\qquad
 \norm{b(z)+\nabla_\xi H(\norm{\xi})}\le d .
\]

Suppose $r\ge R$. By \eqref{eq:bz} and $\norm z<3R$,
\[
 \norm{b(z)}\le4C_*r,\qquad
 \norm{z-\xi}=\norm{b(z)}/\tau\le r/2,\qquad \norm z\ge r/2 .
\]
In particular $\sqrt{k}\le2\norm{z}/R_0$ and
$\norm{b(z)}\le8C_*\norm{z}$. Substituting $\xi=z-b(z)/\tau$
and using the lower bound in \eqref{eq:bz} yields
\begin{align*}
 \ip{b(z)}{\xi}
 &=\ip{b(z)}{z}-\frac{\norm{b(z)}^2}{\tau}
 \ge c_*\norm{z}^2-C_*\sqrt{k}\norm{z}-\frac{\norm{b(z)}^2}{\tau}\\
 &\ge\left(c_*-\frac{2C_*}{R_0}-\frac{64C_*^2}{\tau}\right)\norm{z}^2
 \ge\frac{3c_*}{8}\norm{z}^2\ge\frac{3c_*}{32}r^2 .
\end{align*}
Projecting the residual onto $\xi/r$ and using $H'(r)\ge0$ yields
\[
 d\ge \frac{\ip{b(z)}\xi}{r}+H'(r)\ge\frac{3c_*}{32}r>1/100,
\]
a contradiction. Hence $r<R$ and $\nabla_\xi H(\norm\xi)=0$, which
gives $\tau\norm{z-\xi}=\norm{b(z)}\le d$.
\end{proof}

\section{Oracle bounds for adaptive queries and arbitrary outputs}\label[appendix]{app:info}
\subsection{A coupling argument for full-Hessian queries}
Fix the public parameters and the dimension before sampling the
instance. Let $S$ be the independent private seed with law $\lambda$.
We write $x$ for the entire query. For hypothetical histories,
project the proposed dual variable onto its feasible set and the
reported vector onto the unit ball. These projections leave
admissible actions unchanged. Pad a stopped run to the fixed
budget $B_q$ with a feasible query, retaining the output.

\begin{lemma}[Comparison of the actual and virtual oracles]\label[lemma]{lem:virtual}
Let $U_1,\ldots,U_H$ describe the instance, $B_q<H$ and
$\mathcal F_j=\sigma(S,U_1,\ldots,U_j)$. At query $j$, a virtual
oracle returns a Borel function $R_j(x,U_{1:j})$. For the virtual
run, suppose that each of the following implications holds on
$\bigcap_a E_{ja}$ for a finite family of tests. At $j\le B_q$
the virtual and actual replies at the virtual query coincide.
At $j=B_q+1$ the virtual output fails the success criterion.
If $\Pr(E_{ja}^c\mid\mathcal F_{j-1})\le p_{ja}$ almost surely,
then the success probability is at most $\sum_{j,a}p_{ja}$.
\end{lemma}
\begin{proof}
Run both oracles with the same seed. By induction, the virtual
query at round $j$ is $\mathcal F_{j-1}$-measurable and the virtual
output is $\mathcal F_{B_q}$-measurable. On $\bigcap_{j,a}E_{ja}$
the two runs have identical histories and outputs, so both fail.
The union bound and iterated expectation give
\[
 \Pr(\mathrm{success})\le
 \sum_{j,a}\mathbb E[\Pr(E_{ja}^c\mid\mathcal F_{j-1})]
 \le\sum_{j,a}p_{ja}.
\]
The tests are never disclosed. In particular, the conditional
bounds do not condition on previous tests having passed.
\end{proof}

\begin{lemma}[Correlation with the last direction]\label[lemma]{lem:transcript}
There exists a finite common block dimension for the instance in
\cref{sec:lower} such that, for any adaptive algorithm making at
most $H/2$ full-Hessian queries, the probability of returning a
vector in the unit ball whose inner product with $u_H$ is at least
$3/80$ is bounded by $1/6$.
\end{lemma}
\begin{proof}
\emph{Step 1. The virtual oracle.}
Set $B_q=\lfloor H/2\rfloor$ and $U_i=u_i$ in \cref{lem:virtual}.
At query $j$, omit all edges with left depth at least $j$ from
\eqref{eq:lift}. At depths greater than $j$, replace the functions
$V,V_c,q,h$ of hidden scores by zero and explicit entrance
directions by zero. Keep all other terms. The value and first two
derivatives of this function depend measurably only on the query
and $u_1,\ldots,u_j$.

\smallskip\noindent\emph{Step 2. Predictable tests.}
For $d\ge j$, independence and rotational invariance imply
$\mathbb E[u_du_d^\top\mid\mathcal F_{j-1}]=I/d_b$.
For each $\mathcal F_{j-1}$-measurable mark $x$ let
$E_{ja}=\{|\ip x{u_d}|<b\}$. Then
\[
 \Pr(E_{ja}^c\mid\mathcal F_{j-1})
 \le b^{-2}x^\top\mathbb E[u_du_d^\top\mid\mathcal F_{j-1}]x
 =\norm x^2/(d_b b^2).
\]
Before revealing $u_j$, test every truncated state at depths $d\ge j$
against $u_d$ with threshold
$\theta_*=\min_g\delta_g/8$, and each such chain node with threshold
$\alpha/4$. Test also the final unit vector against $u_H$ at threshold
$3/80$. These tests are only for analysis. The public
truncations and node constraints give norms at most $20$ and $200N$,
respectively. There are at most $M+2Mk$ truncated states and $MkN$ nodes per query,
including repeated directions. With a budget of $B_q$ queries the
failure probability is at most
\[
 \frac{B_q}{d_b}\left((M+2Mk)\frac{400}{\theta_*^2}
                  +MkN\frac{16(200N)^2}{\alpha^2}\right)
 +\frac{1}{d_b(3/80)^2}.
\]
Choose $d_b$ to make this bound at most $1/6$, independently of
the algorithm.

\smallskip\noindent\emph{Step 3. Local equality of the two payoffs.}
On the test events every omitted edge has endpoint difference
less than $\alpha/2$ in modulus. Thus $\psi$ vanishes locally.
At each omitted score $t$, $|t|<\delta_g/8$ makes $V_{g,B}$ and
$q$ locally zero. Every omitted $h$ has a locally zero factor, as
shown below.
\[
\begin{array}{c|c}
 \text{occurrence}&\text{factor}\\ \hline
 h(T_l)\text{ in }C &q(T_{l+1})\\
 h(T_l)\text{ in }G_l &q(t_{ln})\\
 h(t_i)\text{ in a reverse term}&q(t_{i+1})\\
 h(t_i)\text{ in a transition}&q(t_{i-1})
\end{array}
\]
The predecessor in the last row has the same depth. An omitted
entrance direction is multiplied by $q_{i-1}$ for $i>1$ and by
$q(T_{l-1})$ through $A_l$ for $i=1$. The first entrance is public.
Thus the two payoffs agree in an ambient neighborhood of the query,
including at boundary points. All derivatives through order two
coincide. The final test excludes the required correlation, so
\cref{lem:virtual} proves the claim.
\end{proof}

\subsection{An HVP lower bound under Hessian Lipschitz continuity}\label{sec:dhvp}
To keep the Hessian Lipschitz constant bounded on a longer path,
replace each edge cost in \eqref{eq:chain} by
\[
 F_i(a,b')=\tfrac12\norm{b'-U_i a}^2,\qquad
 U_i=O_{i+1}O_i^\top,\qquad u_i=O_i e_1 .
\]
Here $a,b'$ are adjacent node vectors, $O_0=I$, and $O_1,\ldots,O_H$
are independent Haar matrices on $O(d_b)$. Adjacent stages use
the same rotation at a shared depth. We allow simultaneous products
with all $U_i$ and $U_i^\top$ and call vectors tested for
correlation with $u_i$ marks at depth $i$.

\begin{lemma}[Simultaneous matrix actions on a path]\label[lemma]{lem:dhaar}
Fix bounds, independent of the block dimension, on the number of
marked vectors per depth and round (including final marks) and on the
number of forward and transpose products per edge and round.
All input vectors and marks in a round depend only on the private
seed and earlier replies. The algorithm may also learn $u_j$ at the
end of round $j$. For any $T<H$ and $b>0$, a common dimension
can be chosen so that with probability at least $15/16$ all marks
at depths $i\ge j$ chosen before round $j\le T$ and all final marks
at $i>T$ satisfy $|\ip x{O_i e_1}|\le b\norm x$.
\end{lemma}
\begin{proof}
We adapt \citet[Appendix E]{wu} to a single path. Include each
product input among the marks at its source depth.

\smallskip\noindent\emph{Step 1. Conditional completion.}
Freeze all inputs before the first exposure of each round. Record
the seed and every exposed pair of vectors, in order. To compute
$U_i x=O_{i+1}(O_i^\top x)$, expose a preimage followed by its image
at the neighboring depth. The reverse order of layers gives
$U_i^\top x$. At depth zero use the identity. For $i>0$,
represent the known part of $O_i$ by an isometry $L_i:B_i\to C_i$
from an auxiliary subspace to a physical subspace. To reveal the
preimage of a vector $x$, put $r=x-\Pi_{C_i}x$. If $r\ne0$, draw a
fresh standard Gaussian $g$ and set
\[
 v=\frac{\Pi_{B_i^\perp}g}{\norm{\Pi_{B_i^\perp}g}},\qquad
 O_i^\top x=L_i^\top\Pi_{C_i}x+\norm r v .
\]
Extend $L_i$ by the pair $(v,r/\norm r)$. If $r=0$, only the known
component is needed. These maps are Borel using orthonormal bases
formed by the stored pairs and a fixed fallback for null events.
We choose the dimension larger than the total number of possible
pairs. For an image, we interchange the roles of the two spaces and
sample a fresh Gaussian vector in the physical space.

Condition on the record $\mathcal R$ before each exposure.
Inductively, the remaining completions have product law $\prod_i K_i$
with $K_i$ uniform on isometries $B_i^\perp\to C_i^\perp$ for $i>0$.
This holds initially by independence. For a fixed nonzero residual,
invariance under rotations of $B_i^\perp$ makes its unit preimage uniform.
Given that pair, the stabilizer of the pair acts transitively on
the remaining completions. Its invariant probability is unique by
Haar averaging. Thus the new kernel $K'_i$ is uniform on the smaller
complements. For bounded Borel $f_l$ and new pair $Y$ at layer $i$,
disintegration of the product gives
\[
 \mathbb E[\prod_l f_l(O_l)\mid\mathcal R,Y]
 = K'_i f_i\prod_{l\ne i} K_l f_l .
\]
The layer and residual are fixed conditionally on $\mathcal R$.
The image case exchanges the two spaces. This proves the induction
also for the disclosure of $O_j e_1$. Completing all remaining
maps at the end therefore reproduces the original joint experiment.

\smallskip\noindent\emph{Step 2. Propagation by one edge.}
Reserve a deterministic number $m_G$ of independent standard
Gaussians for all possible preimage exposures, including final
marks, and denote their span by $V$. Use independent randomness for
images. In each round take all preimages first, then the images for
adjacent edges, and finally disclose $O_j e_1$.
We prove by induction that after round $j$, $B_i\subset V$ at all
depths $i>j$. At $j=0$ these spaces are zero. If $i\ge j$, its
old preimage component belongs to $B_i\subset V$ and the new direction
is proportional to $g-\Pi_{B_i}g\in V$. This remains true after each
preimage in that round. For $i>j$ the image operations add only
previously formed preimages from $i-1,i+1\ge j$. The final disclosure
adds $e_1$ only to $B_j$. Thus $B_i\subset V$ for $i>j$ after
round $j$. Expose the preimages of the final marks at depths
$i>T$ in the same way. For each mark under consideration,
$O_i^\top x\in V$ at its exposure, and hence
$|\ip{x}{u_i}|\le\norm{x}\norm{\Pi_Ve_1}$.

\smallskip\noindent\emph{Step 3. One event for all marks.}
By rotational invariance $\mathbb E\Pi_V=(\mathbb E\dim V)I/d_b$.
Consequently,
\[
 \Pr(\norm{\Pi_V e_1}>b)
 \le\frac{\mathbb E\dim V}{d_b b^2}\le\frac{m_G}{d_b b^2}.
\]
Choose $d_b$ larger than both the maximum number of exposed pairs
and $16m_G/b^2$.
\end{proof}

\begin{corollary}[HVP lower bound on the rotated path]\label[corollary]{cor:dpath}
For fixed $L,\rho,D,\Delta>0$, any randomized algorithm for finding
an $\eps$-stationary point on $\mathcal F(L,\rho,D,\Delta)$ requires
$\Omega(\eps^{-3})$ calls to $\mathcal O_{\rm hv}$ in the worst case.
\end{corollary}
\begin{proof}
\emph{Step 1. Simulation.}
Take $N=\lfloor c d_w\sqrt{L/e}\rfloor$, with $c$ specified below,
and $B_q=\lfloor H/2\rfloor$ rounds. Mark each incident node, the
corresponding direction block and each truncated state. Reserve
a mark for the final report. Apply \cref{lem:dhaar} for $B_q$
rounds with $0<b<\min(\theta_*/20,3/80)$, where $\theta_*$ is defined in the
proof of \cref{lem:transcript}.
For an edge with node vectors $a,b'$ and corresponding query
direction blocks $(p_i,q_i)$, the required quantities are
\begin{align*}
 F_i(a,b')&=\tfrac12(\norm a^2+\norm{b'}^2)-\ip{b'}{U_i a},\\
 \nabla F_i(a,b')&=(a-U_i^\top b',b'-U_i a),\\
 \nabla^2 F_i(a,b')(p_i,q_i)&=(p_i-U_i^\top q_i,q_i-U_i p_i).
\end{align*}
All four inputs $a,p_i,b',q_i$ are fixed before the reply.
Scaling and summation require no further products.

\emph{Step 2. Agreement.}
Retain all rotated edges and apply the substitutions of
\cref{lem:transcript} to the other terms. The virtual HVP reply
uses only the products and $u_1,\ldots,u_j$ disclosed by round $j$.
On the event of \cref{lem:dhaar}, each unrevealed state score has
modulus at most $20b<\theta_*$. The local equality in Step~3 of
the proof of \cref{lem:transcript} therefore applies to every
substituted term, for any norm of the HVP direction. Induction
gives identical transcripts.

\emph{Step 3. Verification of the stationarity condition.}
To apply \cref{prop:terminal}, we make the change of variables
$\tilde w_i=O_i^\top w_i$ at each depth. Then
$\norm{w_{i+1}-U_iw_i}=\norm{\tilde w_{i+1}-\tilde w_i}$.
For the connector vectors $a,b$ of a stage in \eqref{eq:chain},
put $\tilde a=O_{\rm in}^\top a$, $\tilde b=O_{\rm out}^\top b$.
By \cref{lem:green} the unrestricted response and optimized value are
\[
 (U\otimes I)\tilde w=r_N(e_0\otimes\tilde a-e_{N-1}\otimes\tilde b),
 \qquad
 \max_w\mathcal H=\norm{\tilde a}^2-\ip{\tilde a}{\tilde b}
                      +\norm{\tilde b}^2,
\]
where $U$ is the scalar matrix in \cref{app:chain}.
The first coordinates of $\tilde a,\tilde b$ are the endpoint
scores $A,B$, so the two directional derivatives in \cref{lem:micro}
are exactly $2A-B$ and $-A+2B$. In
\cref{lem:cdual} the edge cost remains convex and independent of $z$.
The edge Hessian is constant of norm at most four before scaling,
and $eN^2/d_w^2\le c^2 L$. For the full budget choose
$c\le\min(1,(20C)^{-1/2})$ with $C$ from \cref{lem:fhess}.
The node Hessian now has Lipschitz constant zero. The endpoint penalty and
node mass used in \cref{lem:brad,lem:growth} remain present, so
the ball is inactive at the tested connector norm and the maximized
quadratic has the required growth. Thus the gap and terminal transfer
of \cref{prop:terminal,th:lower} hold with this choice of $N$.
Since $e\asymp\eps^2$ and $d_w\asymp D$, rounding gives
\[
 H=Mk(N-1)\gtrsim(\Delta/e)d_w\sqrt{L/e}\asymp\eps^{-3}.
\]

\emph{Step 4. The output.}
The final mark $Z(\bar X_M)/20$ at the virtual output has norm at
most one. By \eqref{eq:output-score}, success requires correlation
at least $3/80$ with $u_H$, impossible on the event in
\cref{lem:dhaar}. The average success probability is thus at most
$1/16$. Some fixed choice of the rotations gives success probability
less than $2/3$.
\end{proof}

\subsection{A first-order upper bound with a prescribed query budget}\label{sec:fixedfirst}

\begin{proposition}[First-order approximation of the proximal point]\label[proposition]{prop:dfirst}
Under \cref{ass:dual,ass:smooth,ass:gap}, if $E_L(x)\le E_L(x_0)$,
one can compute $\hh p$ satisfying $\norm{\hh p-p(x)}\le\eps/(8L)$
in $O(1+L(D+\sqrt{\Delta/L})/\eps)$ first-order calls.
\end{proposition}
\begin{proof}
For a fixed $x$, denote $G_x,s_x,h_x$ by $G,s,h$, respectively.
We initialize $w=v=y_0$, $u_0=x$, $A=0$, and $q=1/(32L)$.
At each iteration, let $a$ be the positive root of $a^2=q(A+a)$
and set $A'=A+a$ and $c=(Aw+av)/A'$. Starting from $u_0$, we apply
twelve gradient descent steps with stepsize $1/(3L)$ to $G(\cdot,c)$
and denote the resulting point by $u$. We then evaluate
$b=-G_y(u,c)$ and set
\[
 z=\Pi_Y(c-qb),\qquad g=(c-z)/q,\qquad
 v'=\Pi_Y(v-ag),\qquad (w',u_0')=(z,u).
\]
Replace $(w,v,A,u_0)$ by $(w',v',A',u_0')$ and repeat.
For $y_*\in\argmin_Y h$ write
$P=A(h(w)-h_*)+\norm{v-y_*}^2/2+2LA\norm{u_0-s(w)}^2$.
By strong convexity and smoothness of $G(\cdot,y)$,
\[
 \tfrac L2\norm{u-s(y)}^2
 \le h(y)+G(u,y)\le\tfrac{3L}2\norm{u-s(y)}^2.
\]
Set $d=\norm{z-c}$, $E=\norm{u_0-s(w)}$ and $F=\norm{u-s(w)}$.
Using convexity and smoothness of $-G(u,\cdot)$ at $c$ together
with $g-b\in N_Y(z)$ gives, for $y=w,y_*$,
\begin{align*}
 h(z)-h(y)
 &\le \ip b{z-y}+\tfrac L2d^2+\tfrac{3L}2\norm{u-s(z)}^2
                   -\tfrac L2\norm{u-s(y)}^2\\
 &\le \ip g{z-y}+\tfrac L2d^2+\tfrac{3L}2\norm{u-s(z)}^2
                   -\tfrac L2\norm{u-s(y)}^2 .
\end{align*}
Multiply these estimates for $w,y_*$ by $A,a$, respectively, and
add the projection inequality for $v'$. Since
$Aw+av=A'c$, $a^2=qA'$ and $qg=c-z$, we obtain
\begin{align}
 P'-P
 &\le A'\ip g{z-c}+\tfrac12 a^2\norm g^2+\tfrac L2A'd^2
     +\tfrac{7L}2A'\norm{u-s(z)}^2
     -\tfrac L2 AF^2-2LAE^2\nonumber\\
 &=-\tfrac{31L}2 A'd^2+\tfrac{7L}2 A'\norm{u-s(z)}^2
     -\tfrac L2 AF^2-2LAE^2 .\label{eq:potential-first}
\end{align}
The primal gradient steps contract by $\theta=(2/3)^{12}<1/100$.
By \cref{lem:reduction},
\begin{align*}
 \norm{u-s(c)}
 &\le\theta\norm{u_0-s(c)}
 \le\theta(E+F+\norm{u-s(c)}),\\
 \norm{u-s(z)}^2&\le2d^2+4(E^2+F^2)/99^2 .
\end{align*}
After the first step $A\ge q$, so $a^2=qA'$ implies $A'\le3A$.
Substitution into \eqref{eq:potential-first} gives $P'\le P$.
At the first step $c=w$, $A'=q$ and $\norm{u-s(c)}\le\theta E$,
so $P_1\le P_0+7Lq\theta^2 E^2$. Using the radius bound
\eqref{eq:radius} and $\sqrt{A'}-\sqrt A\ge\sqrt q/2$ gives
\[
 P_t\le\tfrac32 R^2,\qquad A_t\ge qt^2/4,\qquad
 R=D+\sqrt{\Delta/L}.
\]
For the current primal iterate $u_0$ after $t$ steps,
\eqref{eq:recover} implies
\[
 \norm{u_0-p(x)}
 \le\norm{u_0-s(w)}+\norm{s(w)-p(x)}
 \le3\sqrt{P_t/(LA_t)}\le42R/t .
\]
Taking $t=\lceil400LR/\eps\rceil$ suffices. Each iteration uses
at most thirteen first-order queries.
\end{proof}

\subsection{A full-Hessian lower bound without a uniform Lipschitz bound}
Without \cref{ass:hess}, the restriction on the length of the chain
comes from the bound on the norm of the Hessian. This allows us to
use the construction of \cref{lem:transcript} with a larger value of
$N$.

\begin{corollary}\label[corollary]{cor:dnorho}
For fixed $L,D,\Delta>0$, the randomized full-Hessian oracle
complexity of finding an $\eps$-stationary point under
\cref{ass:dual,ass:smooth,ass:gap} is bounded below by
$\Omega(\eps^{-3})$.
\end{corollary}
\begin{proof}
Use the scalar edges of \eqref{eq:chain} and the scales in
\eqref{eq:scales}, with $k=1$, $m=c_0 L$ and
$N=\lfloor c_N'd_w\sqrt{L/e}\rfloor$. Retain the choices of
$\tau,T,K_0,C_p$ and $c_N'$ in \cref{app:scaling}. By \cref{lem:fhess},
\[
 \norm{\nabla^2 f}
 \le C\left(\frac{\tau h_0^2c_0}{K_0}+(c_N')^2\right)L
      +L/C_p+L/10\le L.
\]
Here $\delta_c\tau=C_p^2h_0^2c_0\tau/(10K_0)\le1/100$.
The state and cone radii are $O(\eps)$ and the node radius is at
most $D/8$. Thus the diameter bound holds for small $\eps$.
The dual curvature and initial gap estimates remain valid, and
$\eps/(2Ls)=h_0c_0/(2K_0)\le1/4$ gives \eqref{eq:output-score}.
Since the edges remain flat on a neighborhood of zero for each
finite $N$, \cref{lem:transcript} yields
\[
 \Qc{2}{ran}\gtrsim M(N-1)
 \asymp(\Delta/e)d_w\sqrt{L/e}\asymp\eps^{-3}.
\]
\end{proof}

\section{Choice of parameters for the lower bound}\label[appendix]{app:scaling}
Let $q_*=\sqrt{\rho\eps}$, $m_0=\min(L,\sqrt{\rho LD})$, and
$m=c_0m_0$. For fixed $L,\rho,D,\Delta>0$, the following inequalities
hold for all sufficiently small $\eps>0$
\begin{equation}\label{eq:sccond}
 m\ge q_*,\quad \Delta\ge C_0\eps^2/q_*,\quad
 D\ge C_0(\eps/m)(m/q_*)^{7/6}.
\end{equation}
Denoting the curvature parameter of the cone constraint term by
$\delta_c$, we choose the scaling factors as follows.
\begin{align}
 e&=K_0\eps^2/m,\quad s=e/(h_0\eps),\quad
 k=2^{\lceil\log_2(m/q_*)\rceil},\quad a_z=sk^{2/3},\label{eq:scales}\\
 \tau&=\tau_0,\quad T=C_T\tau k^2,\quad
 s_p=C_ph_0\eps/L,\quad\delta_c=Ls_p^2/(10e),\quad P=100\tau T,\nonumber\\
 x&=(ksX,s\xi),\quad y=(a_z z,s_w w,s_pp,s_pt),\quad f=e\mathcal L.\nonumber
\end{align}
Here $M=\lfloor\Delta/(C_\Delta ke)\rfloor$ with $C_\Delta$
given in \cref{lem:cgap}. It follows that $Mk\asymp\Delta/e$ and
the initial optimality gap of the scaled problem is at most
$C_\Delta Mke\le\Delta$. To determine the number of nodes in each
stage, we set
\[
 d_w=c_wD,\qquad
 J_w=\min(d_w\sqrt{L/e},(\rho d_w^3/e)^{2/7}),\qquad
 N=\lfloor c_N'J_w\rfloor.
\]
Finally, we set $s_w=d_w/N$. For all sufficiently small $\eps$,
we have $N\ge2$. The two terms in the definition of $J_w$ correspond
to the bounds on the norm and the Lipschitz constant of the Hessian,
respectively.

\paragraph{Bounds on the derivatives}
The following lemma gives estimates for the scaled function $f$
that are uniform in the dimensions and in the number of groups.
\begin{lemma}[Bounds on the Hessian and its Lipschitz constant]\label[lemma]{lem:fhess}
For an absolute constant $C\ge1$ depending only on the fixed
profiles in \cref{app:lift}, the scaled payoff satisfies
\begin{align*}
 \norm{\nabla^2 f}&\le C(\tau e/s^2+eN^2/d_w^2)+L/C_p+L/10,\\
 \Lip(\nabla^2 f)&\le C(e/(s^3k^2)+\tau e/(Ts^3)
                                      +eN^{7/2}/d_w^3).
\end{align*}

\end{lemma}
\begin{proof}
For $r=2,3$, the mixed derivatives of $B_0=\sum_j A_jG_j$ obey
\begin{equation}\label{eq:local-bounds}
 \norm{D_z^\ell D_X^{r-\ell}B_0}
 \lesssim
 \begin{cases}
 k,&\ell=0,\\
 \sqrt{k},&\ell=1,\\
 1,&2\le\ell\le r .
 \end{cases}
\end{equation}
To verify the uniformity, write the local terms as
$w_\lambda F_\lambda$ with $w_\lambda=e_i$ for a state term,
$1$ for a connector and $k$ for the exit. Include $A_j$ in the
profile. For a direction $d$ in $z$ let
$D_\lambda(d)^2=\sum_{v\ {\rm in}\ \lambda}\norm{d_v}^2$.
For a direction in $X$ put $D_j(d)^2=\norm{d_{j-1}}^2+\norm{d_j}^2$
with missing blocks zero. Each term involves at most four state blocks, with coordinate scales
at least $\sqrt{w_\lambda/2}$. Its derivative with $\ell$ state
directions and $r-\ell$ group directions is bounded in absolute value by
\[
 Cw_\lambda^{1-\ell/2}\prod_{a=1}^\ell D_\lambda(d_a)
                       \prod_{b=1}^{r-\ell} D_j(h_b).
\]
By \eqref{eq:group}, each state block occurs at most eight times.
Hence $\sum_\lambda D_\lambda(d)^2\le8\norm d^2$ and
$\sum_j D_j(h)^2\le2\norm h^2$. For $\ell=0$ use
$\sum_{\lambda\text{ in }j}w_\lambda\le11k$ and apply Cauchy--Schwarz
to two group directions. For $\ell=1$, use
\[
 \sum_{\lambda\text{ in }j}\sqrt{w_\lambda}D_\lambda(d)
 \le\sqrt{11k}\left(\sum_{\lambda\text{ in }j}D_\lambda(d)^2\right)^{1/2}
\]
and apply Cauchy--Schwarz over $j$. For $\ell\ge2$,
$w_\lambda^{1-\ell/2}\le1$, so we can sum over two state directions
by the same argument.
Bounding any remaining factor by the norm of its direction proves
\eqref{eq:local-bounds}.
The pure derivatives of $C(X)$ of orders two and three are $O(k)$.
Thus after scaling the joint Hessian norm from these terms is bounded by
\[
 C e\left(\frac{k}{(ks)^2}+\frac{\sqrt k}{ks\,a_z}+\frac1{a_z^2}\right)
 \lesssim e/s^2.
\]
The third derivative bound is
\[
 C e\left(\frac{k}{(ks)^3}+\frac{\sqrt k}{(ks)^2a_z}
             +\frac1{ks\,a_z^2}+\frac1{a_z^3}\right)
 \lesssim e/(s^3k^2).
\]
Here we used $a_z=sk^{2/3}$. The quadratic terms in $z,\xi$ add
$O(\tau e/s^2)$ to the Hessian bound. By \eqref{eq:scales},
\[
 \tau e/s^2=\tau_0 h_0^2m/K_0,\qquad
 e/(s^3k^2)\le h_0^3\rho/K_0^2 .
\]
We next consider the chain terms. The norm of the Hessian block
corresponding to the connectors is $2d_Ne/a_z^2$, and the norm of
the mixed block is bounded above by
\[
 \frac{er_N N}{a_zd_w}\le e(a_z^{-2}+N^2/d_w^2).
\]
By \cref{lem:brad}, the norm of the block corresponding to the
nodes is at most $6eN^2/d_w^2$. This is the only nonconstant block
of the chain Hessian. Its Lipschitz constant is bounded by
$e(N/d_w)^3\,8\Lip(\psi'')\le6400 eN^{7/2}/d_w^3$.

For the cutoff write $g_T(r)=\tau T^2 g_1(r/T)$ with unit
coefficient in $g_1$. Its radial Hessian eigenvalues are
$-\chi(u)-u\chi'(u)$ and $-\chi(u)$, $u=r/T$, after dividing by
$\tau$. They agree outside the transition, where the varying radial
projector therefore drops out. In the transition its derivative has
norm at most $2/T$, giving the stated modulus after scaling.
The primal--cone cross block and cone curvature have norms $L/C_p$
and $L/10$. Moreover
$\delta_c\tau=C_p^2h_0^2\tau_0m/(10K_0 L)$ is required to be at most $1/100$.
\end{proof}

\paragraph{Diameter and dual curvature}
We next verify that the scaled dual problem has a unique maximizer
and estimate the radii of the three blocks of dual variables.
\begin{lemma}[Dual curvature and diameter]\label[lemma]{lem:fcon}
For the scales in \eqref{eq:scales}, the state, cone and node
curvatures of $-f$ are bounded below jointly by
$\tau e/(2a_z^2),L/10,e/d_w^2$ on the respective blocks.
The radii of the state and cone blocks are of order at most
$(\eps/m)(m/q_*)^{7/6}$ and $m^2/(\rho L)$, respectively.
\end{lemma}
\begin{proof}
By \eqref{eq:scales} and $k\le2m/q_*$, the scaled radii satisfy
\begin{align*}
 4Ra_z&=\frac{4R_0K_0\eps k^{7/6}}{h_0m}
       \lesssim\frac{\eps}{m}\left(\frac{m}{q_*}\right)^{7/6},\\
 \sqrt2 P s_p&=100\sqrt2 C_T C_ph_0\tau_0^2\frac{\eps k^2}{L}
 \le400\sqrt2 C_T C_ph_0\tau_0^2\frac{m^2}{\rho L}.
\end{align*}
Since $m^2\le c_0^2\rho LD$, the latter radius is $O(c_0^2D)$.
Write $\widehat y=(z,w,p,t)$ and $y=D_s\widehat y$, with $D_s$
the diagonal matrix of dual scales. By \cref{lem:cdual},
\[
 -f_{yy}=eD_s^{-1}(-\mathcal L_{\widehat y\widehat y})D_s^{-1}
 \succeq\diag\left(\frac{\tau e}{2a_z^2}I,\frac{e}{d_w^2}I,
                  \frac L{10}I,\frac L{10}\right).
\]
These bounds are positive, giving a unique dual maximizer.
The node radius is $200Ns_w=200c_wD$.
\end{proof}

\paragraph{Choice of constants}
We now specify the order in which the constants are chosen. First,
choose $C_*$ sufficiently large for \cref{lem:growth,lem:cdual}.
Choose $R_0,\tau_0$ to satisfy the first two inequalities in
\eqref{eq:radchoices} and set
$C_T\ge2R_0$, $h_0\ge200$, $C_p\ge20$. With $C$ from
\cref{lem:fhess}, impose
\begin{align*}
 K_0&\ge\max(1,20C\tau_0h_0^2,10C_p^2 h_0^2\tau_0,
                     \sqrt{20C h_0^3},4h_0),\\
 c_0&\le\min(1,(3200\sqrt2 C_T C_p h_0\tau_0^2)^{-1/2}),\\
 c_w&\le1/1600,\qquad
 c_N'\le\min(1,(20C)^{-1/2}),\\
 C_0&\ge\max(4C_\Delta K_0,32\cdot2^{7/6}R_0 K_0/h_0).
\end{align*}
With these choices, we have $T\ge2R$ and $\delta_c\tau\le1/100$.
By \cref{lem:fcon}, each of the three radii is at most $D/8$.
Therefore, the diameter of the Cartesian product of the three
feasible sets is at most $2\sqrt3 D/8$. Moreover, by the definition
of $N$, we have $eN^2/d_w^2\le(c_N')^2L$ and
$eN^{7/2}/d_w^3\le(c_N')^{7/2}\rho$. Substituting these estimates
into the bounds in \cref{lem:fhess}, we obtain
$\norm{\nabla^2 f}\le L$ and $\Lip(\nabla^2 f)\le\rho$.

\paragraph{Length of the path for fixed problem parameters}
Since $q_*=\sqrt{\rho\eps}$, the two right-hand sides for $\Delta$
and $D$ in \eqref{eq:sccond} are respectively $O(\eps^{3/2})$
and $O(\eps^{5/12})$. Moreover $ke\le2K_0\eps^2/q_*$, so
$\Delta/(C_\Delta ke)\ge2$ and $Mk\ge\Delta/(2C_\Delta e)$.
The ratio of the second candidate in $J_w$ to the first is
\[
 \frac{(\rho d_w^3/e)^{2/7}}{d_w\sqrt{L/e}}
 =\frac{\rho^{2/7}e^{3/14}}{L^{1/2}d_w^{1/7}}\longrightarrow0 .
\]
Thus $J_w=(\rho d_w^3/e)^{2/7}$ eventually. Once $c_N'J_w\ge4$,
$N-1\ge c_N'J_w/2$, giving
\[
 H=Mk(N-1)\ge
 \frac{c_N' c_w^{6/7}c_0^{9/7}}{4C_\Delta K_0^{9/7}}
 \Delta m_0^{9/7}\rho^{2/7}D^{6/7}\eps^{-18/7}.
\]

\section{Complexity analysis of the inexact cubic step}\label[appendix]{app:hvp}
In \cref{sec:flift,sec:fsolver}, fix $t$ and write $c=c_t$,
$g_c=g_t$, $H_c=H_t$, $B=B_t$, $F=F_t$ and $\mathcal M=\mathcal M_t$.

\subsection{Gradient and optimality residual of the convex reformulation}\label{sec:flift}
Use the notation of \cref{sec:iapcr}, with $d=y-c$ and $\beta=L/2$.
By \cref{ass:dual,ass:smooth}, $LI\preceq H\preceq3LI$,
$\norm B\le L$ and $0\preceq-C\preceq LI$.

\begin{lemma}[Gradient and residual of the enlarged model]\label[lemma]{lem:fgrad}
The gradient of $\mathcal M$ is $\mathcal L$-Lipschitz on $K$ for
$\mathcal L=20L+2\gamma D$ and can be evaluated with two joint HVPs.
For $n\in N_Y(y)$ and $(G_y,G_q)=\nabla\mathcal M(y,q)$, set
$E=\norm{(G_y+n,G_q)}$. Then
\begin{equation}\label{eq:ftransfer}
 \norm{\nabla F(y)+n}\le\sqrt2 E,\qquad
 \norm{q-H^{-1}Bd}\le E/L .
\end{equation}
\end{lemma}
\begin{proof}
In \eqref{eq:flift-expanded}, the quadratic Hessian blocks
$-C+B^\top B/\beta$, $B^\top(I-H/\beta)$ and $H(H/\beta-I)$
have norms bounded by $3L,5L,15L$, respectively. The largest
row sum of these block bounds is $20L$. The cubic term contributes
at most $2\gamma D$. The two HVPs in \cref{sec:iapcr} give
$G_y=g_c+p-B^\top e/\beta+\gamma\norm d d$ and $G_q=He/\beta-e$.
Since $\nabla F(y)=G_y+B^\top H^{-1}G_q$ and
$\norm{B^\top H^{-1}}\le1$, the first inequality in
\eqref{eq:ftransfer} follows from the Cauchy--Schwarz inequality.
Moreover, $G_q=(H/\beta-I)e$ and $H/\beta-I\succeq I$ imply
$\norm{q-H^{-1}Bd}=\norm{H^{-1}e}\le\norm{G_q}/L$. This proves the
second inequality in \eqref{eq:ftransfer}.
\end{proof}

\subsection{A residual bound for the cubic model}\label{sec:fsolver}

We adapt the accumulative regularization method of
\citet{lanouyangzhang} to obtain the normal vector in \eqref{eq:ihres}.

\begin{lemma}[A bound on the optimality residual]\label[lemma]{lem:far}
Let $F_0$ be convex with $\mathcal L$-Lipschitz gradient on a nonempty
closed convex set $K$, and let $p_0$ minimize $F_0$ on $K$.
Given $x_0\in K$ and $0<\sigma\le\mathcal L$, one can compute
$z\in K$ and $n\in N_K(z)$ such that
\begin{equation}\label{eq:far}
 \norm{\nabla F_0(z)+n}\le6\sigma\norm{x_0-p_0}
\end{equation}
using $O(\sqrt{\mathcal L/\sigma})$ gradients and projections.
The procedure does not require the initial distance.
\end{lemma}
\begin{proof}
Write $R_0=\norm{x_0-p_0}$, $\alpha_i=2^{i-1}\sigma$ and let $J$
be the first index with $\alpha_J\ge\mathcal L$. At stage
$i=1,\ldots,J$ define
\[
 F_i=F_{i-1}+\tfrac{\alpha_i}2\norm{\cdot-x_{i-1}}^2,\quad
 M_i=\mathcal L+\sum_{l=1}^i\alpha_l,\quad
 p_i=\argmin_{x\in K}F_i(x).
\]
Comparison at $p_{i-1}$ gives
$\norm{x_{i-1}-p_i}\le\norm{x_{i-1}-p_{i-1}}$.
Starting with $W=V=x_{i-1}$ and $A=0$, perform
$\lceil16\sqrt{M_i/\alpha_i}\rceil$ iterations. In each iteration
choose the positive root of $M_i a^2=A+a$, set $A'=A+a$, and take
\begin{align*}
 u&=(AW+aV)/A',& W'&=\Pi_K(u-\nabla F_i(u)/M_i),\\
 g&=M_i(u-W'),& V'&=\Pi_K(V-ag).
\end{align*}
Replace $(A,W,V)$ by $(A',W',V')$ and take the last $W$ as $x_i$.
Since $g-\nabla F_i(u)\in N_K(W')$, smoothness and convexity yield
\[
 F_i(W')-F_i(p)\le\ip g{u-p}-\norm g^2/(2M_i)
 \qquad(p\in K).
\]
Weight the inequalities for $p=W,p_i$ by $A,a$, respectively.
The linear terms sum to $a\ip g{V-p_i}$, which cancels against the
projection estimate for $V'$. Since $A'/M_i=a^2$, the potential
$A(F_i(W)-F_i(p_i))+\norm{V-p_i}^2/2$ is nonincreasing.
As $\sqrt{A'}-\sqrt A\ge1/(2\sqrt{M_i})$, the gap after $j$ steps
is at most $2M_i\norm{x_{i-1}-p_i}^2/j^2$.
Strong convexity with modulus $\alpha_i$ gives
\[
 \norm{x_i-p_i}\le\tfrac18\norm{x_{i-1}-p_i}\le8^{-i}R_0 .
\]

Finally take $z=\Pi_K(x_J-\nabla F_J(x_J)/M_J)$ and
$n=M_J(x_J-z)-\nabla F_J(x_J)\in N_K(z)$.
Applying the preceding one-step inequality with $u=x_J$, $W'=z$
and $p=p_J$ gives
$0\le F_J(z)-F_J(p_J)\le
 M_J(\norm{x_J-p_J}^2-\norm{z-p_J}^2)/2$.
Hence $\norm{z-p_J}\le8^{-J}R_0$. Using $M_J\le3\alpha_J$ gives
\[
 \norm{\nabla F_J(z)+n}\le2M_J\norm{z-x_J}
 \le4M_J8^{-J}R_0\le\tfrac32\sigma R_0.
\]
The inequalities $\norm{x_i-x_{i-1}}\le(9/8)8^{1-i}R_0$ and
$\norm{z-x_J}\le2\cdot8^{-J}R_0$ imply
$\norm{z-x_{i-1}}\le2\cdot8^{1-i}R_0$ by summation.
Removing the regularizers adds at most
$\sum_{i=1}^J\alpha_i\norm{z-x_{i-1}}\le(8/3)\sigma R_0$,
proving \eqref{eq:far}. Each gradient of $F_i$ needs one gradient
of $F_0$. The iteration counts sum to $O(\sqrt{\mathcal L/\sigma})$
since $M_i\le5\mathcal L$ and the $\alpha_i$ double.
\end{proof}

\begin{proof}[Proof of \cref{lem:fcubic}]
Let $y_*$ minimize $F$, $d_*=y_*-c$, $r_*=\norm{d_*}$ and
$q_*=H^{-1}Bd_*$. For any $a,b$,
\[
 \ip{\norm a a-\norm b b}{a-b}
 =\tfrac12(\norm a+\norm b)
 \big(\norm{a-b}^2+(\norm a-\norm b)^2\big).
\]
Using $H_c\succeq0$, the monotonicity of $N_Y$ and the optimality
of $y_*$, we obtain for every $n\in N_Y(y)$
\begin{equation}\label{eq:fgrowth}
 \tfrac{\gamma r_*}{2}\norm{y-y_*}\le\norm{\nabla F(y)+n}.
\end{equation}
The initial distance to $(y_*,q_*)$ is at most $\sqrt2 r_*$.
If $r_*=0$, both calls stay at the minimizer. Otherwise the first
call gives a joint residual $E_1\le6\sqrt2\sigma r_*$.
By \eqref{eq:ftransfer} and \eqref{eq:fgrowth}, its output $(y,q)$ satisfies
\[
 \norm{(y-y_*,q-q_*)}
 \le\sqrt2\norm{y-y_*}+E_1/L
 \le\frac{C_0 E_1}{\gamma r_*}.
\]
The second call therefore gives
$\sqrt2 E_2\le72C_0\sigma^2/\gamma\le\xi$.
Combining this bound with \cref{lem:fgrad} gives \eqref{eq:ihres}.
By \cref{lem:far}, the two applications require a total of
$O(\sqrt{\mathcal L/\sigma})$ gradient evaluations and projections.
Each gradient evaluation requires two HVPs, and the projection onto
$K$ only involves a projection of the first component onto $Y$.
\end{proof}

\subsection{Acceleration with inexact cubic steps}\label{sec:facc}
Fix $x$ with $E_L(x)\le E_L(x_0)$. Use $P_t,r_t$ from \cref{app:acc}
and $\nu_t,\lambda_t$ from \eqref{eq:ihres} and \eqref{eq:ihlambda}.

\begin{lemma}[Effect of the cubic residual]\label[lemma]{lem:fpotential}
If $\lambda_t\le\lambda_0$, then $h(z_t)-h_*\le\eta$.
Every update with $\lambda_t>\lambda_0$ satisfies
\begin{equation}\label{eq:fstep}
 P_t-P_{t-1}\le
 -\frac{\theta_t A'_t\lambda_t^3}{4\gamma^2}
 +\frac{\eta}{1024T}\theta_t A'_t .
\end{equation}
\end{lemma}
\begin{proof}
By \eqref{eq:ihres} and the Taylor estimate in \cref{lem:cubic-cost},
\[
 \norm{\nabla h(z_t)+n_t+\nu_t d_t}
 \le \frac{\nu_t^2}{2\gamma}+\xi+\delta,
 \qquad \norm{g(z_t)-\nabla h(z_t)}\le\delta .
\]
If $\lambda_t\le\lambda_0$, both $\nu_t$ and $\mu$ are at most
$\lambda_0$. Convexity and $n_t\in N_Y(z_t)$ give
\[
 h(z_t)-h_*\le D\norm{\nabla h(z_t)+n_t}
 \le D\left(\frac{3\lambda_0^2}{2\gamma}
           +\frac{\lambda_0^2}{64\gamma}+\delta\right)\le\eta .
\]
For the rest of the proof $\lambda_t>\lambda_0$. The cancellation
in \cref{lem:atrial} uses only the updates and the accuracy of
$g(z_t)$. Since $a_t^2/(2\theta_t A'_t)=\theta_t/(4\ell_t)
\le1/(4\lambda_t)$, it yields
\begin{equation}\label{eq:fchange}
 \frac{P_t-P_{t-1}}{\theta_t A'_t}
 \le\ip{r_t}{d_t}+\frac{\norm{r_t}^2}{4\lambda_t}+D\delta .
\end{equation}
By \eqref{eq:precision}, $2\delta\le\lambda_t^2/(12\gamma)$
and $D\delta\le\lambda_t^3/(64\gamma^2)$.

If $\nu_t\ge\mu$, then $\lambda_t=\nu_t$ and
$\norm{r_t+\lambda_t d_t}
 \le\left(\tfrac12+\tfrac1{64}+\tfrac1{12}\right)
       \lambda_t\norm{d_t}
 \le\tfrac23\lambda_t\norm{d_t}$.

Completing the square as in \cref{lem:atrial} bounds the right-hand
side of \eqref{eq:fchange} by $-\lambda_t^3/(4\gamma^2)$.

If $\nu_t<\mu$, then $\lambda_t=\mu$ and $\norm{d_t}<\mu/\gamma$.
The Taylor estimate gives
$\norm{r_t}\le3\nu_t^2/(2\gamma)+\xi+2\delta\le2\mu^2/\gamma$.
Hence the right-hand side of \eqref{eq:fchange} is at most
\[
 (3+1/64)\frac{\mu^3}{\gamma^2}
 \le -\frac{\lambda_t^3}{4\gamma^2}+\frac{4\mu^3}{\gamma^2}.
\]
By \eqref{eq:ihparams}, $4\mu^3/\gamma^2\le\eta/(1024T)$,
which proves \eqref{eq:fstep} in both cases.
\end{proof}

\begin{proof}[Proof of \cref{lem:fdual}]
By \cref{lem:fpotential}, it suffices to consider the case in which
all $T$ updates are performed. Suppose, to the contrary, that
$h(w_T)-h_*>\eta$. Then $P_T>\eta A_T$. Summing \eqref{eq:fstep}
over $t=1,\ldots,T$ and using $\theta_t A'_t\le A_t\le A_T$ and
$P_0\le D^2/2$, we obtain the following inequality with
$\kappa=1-1/1024$.
\begin{equation}\label{eq:fsum}
 \kappa\eta A_T+
 \sum_{j=1}^T\frac{\theta_j A'_j\lambda_j^3}{4\gamma^2}
 \le D^2/2 .
\end{equation}
Since $\lambda_0<\lambda_t\le\gamma D$, \cref{lem:apairs} gives
\[
 ((T-B)/2)^{7/2}\le27\sqrt{128}\,\gamma D A_T
 \le\frac{27\sqrt{128}}{2\kappa}\frac{\gamma D^3}{\eta}
 <160\frac{\gamma D^3}{\eta},
\]
contradicting \eqref{eq:budget}.
\end{proof}

\end{document}